\documentclass[11pt]{amsart}
\usepackage[letterpaper,margin=1in]{geometry}
\usepackage[T1]{fontenc}
\usepackage{lmodern}
\usepackage{amsmath,amssymb,amsthm,mathtools,aliascnt}
\usepackage[expansion=false]{microtype}
\usepackage{xcolor}

\definecolor{FBBlue}{HTML}{0000A6}
\definecolor{FBOrange}{HTML}{BF6000}
\definecolor{FBInk}{HTML}{000000}
\definecolor{FBGray}{HTML}{595959}
\definecolor{FBMuted}{HTML}{8C8C8C}
\definecolor{FBGrid}{HTML}{E6E6E6}
\definecolor{FBBlueFill}{HTML}{D1D1EF}
\definecolor{FBBlueWash}{HTML}{F0F0FA}
\definecolor{FBBlueBorder}{HTML}{BFBFE9}
\definecolor{FBOrangeFill}{HTML}{FAF2EB}
\definecolor{FBPanel}{HTML}{FAFAFA}
\definecolor{FBBorder}{HTML}{D9D9D9}

\usepackage[shortlabels]{enumitem}
\usepackage{graphicx}
\usepackage{tikz}
\usetikzlibrary{arrows.meta,positioning,calc,fit,decorations.pathreplacing}
\usepackage[section]{placeins}
\usepackage{xurl}
\usepackage{booktabs,longtable,etoolbox,needspace}
\usepackage{array}
\usepackage[colorlinks=true,linkcolor=black,citecolor=black,urlcolor=black]{hyperref}
\usepackage[capitalise,nameinlink]{cleveref}

\newcommand{\doi}[1]{\href{https://doi.org/#1}{\nolinkurl{#1}}}
\setlist{itemsep=2pt,topsep=4pt}
\graphicspath{{figures/}}

\theoremstyle{plain}
\newtheorem{mainthm}{Theorem}

\newtheorem{theorem}{Theorem}[section]
\newaliascnt{proposition}{theorem}
\newtheorem{proposition}[proposition]{Proposition}
\aliascntresetthe{proposition}
\newaliascnt{lemma}{theorem}
\newtheorem{lemma}[lemma]{Lemma}
\aliascntresetthe{lemma}
\newaliascnt{corollary}{theorem}
\newtheorem{corollary}[corollary]{Corollary}
\aliascntresetthe{corollary}
\theoremstyle{definition}
\newaliascnt{definition}{theorem}
\newtheorem{definition}[definition]{Definition}
\aliascntresetthe{definition}
\newaliascnt{example}{theorem}
\newtheorem{example}[example]{Example}
\aliascntresetthe{example}
\newaliascnt{problem}{theorem}
\newtheorem{problem}[problem]{Problem}
\aliascntresetthe{problem}
\newaliascnt{assumption}{theorem}
\newtheorem{assumption}[assumption]{Assumption}
\aliascntresetthe{assumption}
\newaliascnt{remark}{theorem}
\newtheorem{remark}[remark]{Remark}
\aliascntresetthe{remark}
\crefname{mainthm}{Theorem}{Theorems}
\crefname{proposition}{Proposition}{Propositions}
\Crefname{mainthm}{Theorem}{Theorems}
\Crefname{proposition}{Proposition}{Propositions}
\crefname{lemma}{Lemma}{Lemmas}
\Crefname{lemma}{Lemma}{Lemmas}
\crefname{corollary}{Corollary}{Corollaries}
\Crefname{corollary}{Corollary}{Corollaries}
\crefname{definition}{Definition}{Definitions}
\Crefname{definition}{Definition}{Definitions}
\crefname{example}{Example}{Examples}
\Crefname{example}{Example}{Examples}
\crefname{problem}{Problem}{Problems}
\Crefname{problem}{Problem}{Problems}
\crefname{assumption}{Assumption}{Assumptions}
\Crefname{assumption}{Assumption}{Assumptions}
\crefname{remark}{Remark}{Remarks}
\Crefname{remark}{Remark}{Remarks}
\numberwithin{equation}{section}

\newcommand{\R}{\mathbb{R}}
\newcommand{\C}{\mathbb{C}}
\newcommand{\Z}{\mathbb{Z}}

\newcommand{\Tk}{\mathbb{T}_k}
\newcommand{\Hil}{\mathcal{H}}
\newcommand{\Dom}{\mathcal{D}}
\newcommand{\cW}{\mathcal{W}}
\newcommand{\cF}{\mathcal{F}}
\newcommand{\cC}{\mathcal{C}}
\newcommand{\ip}[2]{\langle #1,#2\rangle}
\newcommand{\norm}[1]{\lVert #1\rVert}
\newcommand{\abs}[1]{\lvert #1\rvert}
\newcommand{\spec}{\sigma}

\DeclareMathOperator{\Ran}{Ran}
\newcommand{\Ker}{\ker}
\DeclareMathOperator{\dist}{dist}
\DeclareMathOperator{\diag}{diag}
\DeclareMathOperator{\Imag}{Im}
\newcommand{\sk}{s_k}
\newcommand{\one}{\mathbf{1}}
\newcommand{\eps}{\varepsilon}
\newcommand{\dd}{\,\mathrm{d}}
\newcommand{\Ck}{C_k}
\renewcommand{\epsilon}{\varepsilon}
\newcommand{\eqdef}{\coloneqq}

\newcommand{\proofstep}[1]{\par\smallskip\Needspace{3.5\baselineskip}\noindent\emph{#1.}\enspace}
\allowdisplaybreaks[2]
\makeatletter
\def\@textbottom{\vskip\z@ plus 14pt}
\makeatother
\AtBeginDocument{\setlength{\parskip}{0pt plus .7pt}}
\BeforeBeginEnvironment{theorem}{\Needspace{3.5\baselineskip}}
\BeforeBeginEnvironment{proposition}{\Needspace{3.5\baselineskip}}
\BeforeBeginEnvironment{lemma}{\Needspace{3.5\baselineskip}}
\BeforeBeginEnvironment{corollary}{\Needspace{3.5\baselineskip}}
\BeforeBeginEnvironment{assumption}{\Needspace{3.5\baselineskip}}
\BeforeBeginEnvironment{definition}{\Needspace{3.5\baselineskip}}
\BeforeBeginEnvironment{example}{\Needspace{3.5\baselineskip}}
\BeforeBeginEnvironment{remark}{\Needspace{3.5\baselineskip}}
\BeforeBeginEnvironment{problem}{\Needspace{3.5\baselineskip}}

\begin{document}
\title[Incidence Kernels and Flat Bands]{Incidence Kernels and Flat Bands\\on Edge-Decorated Graphs}
\hypersetup{
  pdftitle={Incidence Kernels and Flat Bands on Edge-Decorated Graphs},
  pdfauthor={Moises Gomez Solis},
  pdfsubject={Spectral graph theory and edge decorations},
  pdfkeywords={Flat bands, incidence operators, edge-decorated graphs, Jacobi cells, spectral isolation, nonamenability}
}
\author[M. Gomez Solis]{Moises Gomez Solis}
\address{Department of Mathematics, Louisiana State University, 303 Lockett Hall, Baton Rouge, LA 70803-4918, USA}
\email{mgome29@lsu.edu}
\date{}
\subjclass[2020]{Primary 47A10, 05C63. Secondary 05C50, 47B36, 47B39, 81Q35}
\keywords{Flat bands, incidence operators, edge-decorated graphs, Jacobi cells,
spectral isolation, nonamenability}

\begin{abstract}
Let each edge of an infinite connected graph of bounded degree
carry the same reflection-symmetric Jacobi cell with equal
endpoint couplings. An arbitrary self-adjoint operator $B$, possibly
unbounded or nonlocal, acts on the base vertices. At each Dirichlet
eigenvalue $\mu_i$ of the cell (a \emph{cell energy}), the eigenspace
is the isometric image
of the kernel of a signed incidence operator $N_i$ and is independent
of $B$. If $\ker N_i\ne\{0\}$, then $\mu_i$ is isolated exactly when
$B$ is bounded and $N_i^*$ is bounded below. We characterize the latter
condition by signed edge expansion. For antisymmetric cell eigenvectors on
any base graph and for all cell eigenvectors on bipartite base graphs,
this condition is equivalent to nonamenability. For example, neither cell energy of the extended
Lieb lattice is isolated. On regular trees of degree at least three,
each cell energy has infinite multiplicity and every nonzero
eigenvector at that energy has infinite support. We compute the
eigenprojections and enclose the spectrum by Schur reduction.
When $N_i^*$ is bounded below, one of the two constant potentials
$v_-$ and $v_+$ minimizes the distance from $\mu_i$ to the rest of
the spectrum among all $B$ with spectrum in $[v_-,v_+]$.
We determine the large-interval asymptotics of this minimum on
trees and show how unequal endpoint weights can destroy the common
eigenspaces.
\end{abstract}

\maketitle
\vspace{-6pt}

\section{Introduction}\label{sec:intro}
We replace each edge of an infinite connected graph of bounded degree
by a finite path. The interior vertices carry a Jacobi matrix, which
we call a \emph{Jacobi cell}. Subdivision preserves the geometric
realization of the graph up to homeomorphism but can introduce
eigenvalues of infinite multiplicity. We ask which eigenspaces persist
as the operator on the base vertices varies and when the corresponding
eigenvalues are isolated.

For a fixed reflection-symmetric cell with equal endpoint couplings,
the same incidence operator answers both questions. At a Dirichlet
eigenvalue of the cell, square summability forces the base values of
an eigenvector to vanish. The edge amplitudes must then cancel at
each base vertex, and the incidence kernel describes exactly these
amplitudes. When the kernel is nonzero and the base operator is bounded,
isolation is equivalent to the adjoint of the incidence operator
being bounded below.

Inserting one vertex into each edge of the square lattice gives the
Lieb lattice \cite{LAF18,Lieb89}. Inserting two gives the extended
Lieb lattice \cite{BP19}. In the latter case a single square supports
an eigenvector at each of the two cell energies, and neither energy is
isolated. For the same two-site cell on a regular tree of degree at
least three, every eigenvector at either energy has infinite support.
Both energies are isolated precisely when the base operator is bounded.

\subsection{Setting and notation for the main results}\label{sec:intro-setting}
Let $G_0=(V_0,E_0)$ be an infinite connected simple graph of bounded degree, with
oriented edges $e=(u_e,w_e)$. Replace each edge by a path whose $m$ interior
vertices carry a real reflection-symmetric Jacobi matrix $Q$ with
positive off-diagonal entries $c_1,\ldots,c_{m-1}$. Couple the first
and last interior vertices to $u_e,w_e$, respectively, with strength $\alpha>0$.
Write $\mathbf e_a$ for the standard basis of $\C^m$ and put
\[
 \Hil_0=\ell^2(V_0),\qquad
 \Hil_1=\bigoplus_{e\in E_0}\C^m,\qquad
 D=\bigoplus_{e\in E_0}Q.
\]
For a self-adjoint $B$ on $\Hil_0$, define
\[
 (Xf)_e=\alpha\bigl(f(u_e)\mathbf e_1+f(w_e)\mathbf e_m\bigr),
 \qquad
 J_B=\begin{pmatrix}B&X^*\\X&D\end{pmatrix},
 \qquad \Dom(J_B)=\Dom(B)\oplus\Hil_1.
\]
The degree bound makes $X$ bounded, so $J_B$ is self-adjoint
(\cref{lem:sa}). For multiplication by a real potential $V$ we write $J_V=J_{M_V}$,
and $J_v$ denotes the operator with constant base potential $v$.

The Dirichlet eigenvalues of the cell are the eigenvalues of $Q$,
obtained by setting the values at the two base endpoints to zero.
We call them \emph{cell energies}. A cell energy is a \emph{flat band}
if its eigenspace for $J_B$ is infinite dimensional. Order the cell
energies and choose real normalized eigenvectors so that
\[
 \mu_1>\cdots>\mu_m,\qquad Q\psi_i=\mu_i\psi_i,
 \qquad\psi_i(1)>0,\quad\psi_i(m)=\eps_i\psi_i(1),
 \qquad\eps_i=(-1)^{i-1}.
\]
We call $\psi_i$ the $i$th \emph{cell mode}. It is symmetric if
$\eps_i=1$ and antisymmetric if $\eps_i=-1$.
Define the signed incidence operator $N_i\colon\ell^2(E_0)\to\Hil_0$
and the isometry $U_i\colon\ell^2(E_0)\to\Hil_0\oplus\Hil_1$ by
\[
 (N_ic)(x)=\sum_{u_e=x}c_e+\eps_i\sum_{w_e=x}c_e,
 \qquad U_ic=\bigl(0,(c_e\psi_i)_e\bigr).
\]
For the regular tree $\Tk$ we use the bipartite orientation and put
$q=k-1$ and $s_k=2\sqrt q$. We denote line-graph distance by $d_L$.

\subsection{Eigenspaces}\label{sec:intro-results}
The incidence equation gives the complete cell-energy eigenspace on an
infinite base. On regular trees, its projection can also be computed
explicitly.

\begin{mainthm}[Common cell-energy eigenspaces]\label{main:protected}
\begin{enumerate}[(a)]
\item Suppose $G_0$ is infinite and connected with bounded degree.
For every self-adjoint $B$ on $\ell^2(V_0)$ and every $i$,
\[
 \Ker(J_B-\mu_i)=\cF_i\eqdef U_i\Ker N_i.
\]
Let $\Pi_i$ denote the orthogonal projection onto $\cF_i$. Then
$\cF=\bigoplus_i\cF_i$ reduces $J_B$, and $\cF^\perp$ is the smallest
closed reducing subspace containing every base vector $\delta_x$,
$x\in V_0$ (\cref{thm:persistence,prop:reducing}).
\item If $G_0=\Tk$ with $k\ge3$, each $\cF_i$ is infinite dimensional
and contains no nonzero finitely supported vector (\cref{prop:kerN}).
In the bipartite
orientation its projection has kernel
\[
 \Pi_i\bigl((e,a),(e',a')\bigr)=\frac{k-2}{k}\,
 \psi_i(a)\psi_i(a')\Bigl(-\frac1q\Bigr)^{d_L(e,e')},
\]
with zero base rows and columns (\cref{cor:tree-persistence}).
\end{enumerate}
\end{mainthm}

On any such graph, the infinite-dimensional summands of $\cF$
form the \emph{flat-band sector}. On $\Tk$ with $k\ge3$, this sector
is all of $\cF$, and the base spectral measures determine the maximal
spectral type of the restriction to $\cF^\perp$ (\cref{cor:consequences}).

\subsection{Isolation at the cell energies}\label{sec:intro-geometry}
Write $A$ for the adjacency operator of $G_0$ and $D_{\deg}$ for multiplication
by the vertex degree. For each cell energy put
\begin{equation}\label{eq:intro-bottom}
 L_i\eqdef N_iN_i^*=D_{\deg}+\eps_i A,\qquad
 \lambda_i\eqdef\inf\spec(L_i)
 =\inf_{\norm f=1}\sum_{e\in E_0}|f(u_e)+\eps_i f(w_e)|^2 .
\end{equation}
Thus $L_i$ is the usual combinatorial Laplacian $\Delta_0=D_{\deg}-A$ for
$\eps_i=-1$ and the signless Laplacian for $\eps_i=1$.
On a bipartite graph, changing the sign of $f$ on one vertex class
interchanges the two operators.

\begin{mainthm}[Geometric criterion for isolation]\label{main:geometry}
Let $G_0$ be infinite and connected, of bounded degree, and let $B$ be
self-adjoint on $\Hil_0$. Suppose $\Ker N_i\ne\{0\}$. Then
\[
 \mu_i\text{ is isolated in }\spec(J_B)
 \quad\Longleftrightarrow\quad
 B\text{ is bounded and }\lambda_i>0.
\]
If $\eps_i=-1$ or $G_0$ is bipartite, then $\lambda_i>0$ is
equivalent to nonamenability of $G_0$, that is,
\[
 \inf_{\substack{\Gamma\subset V_0\\0<|\Gamma|<\infty}}
 \frac{|\partial_E \Gamma|}{|\Gamma|}>0,
\]
where $\partial_E \Gamma$ consists of the edges with exactly one endpoint
in $\Gamma$.
\end{mainthm}

Only for symmetric modes ($\eps_i=1$) on a nonbipartite graph
does the edge criterion require a second count. It measures how
many internal edges fail to join opposite signs, even after the
best choice of signs on $\Gamma$ (\cref{prop:expansion}).
The chain of triangles in \cref{ex:parity} distinguishes the two
parities on the same graph.

\subsection{Spectral enclosures and the isolation radius}
On any base graph define the \emph{isolation distance} at $\mu_i$ by
\[
 d_i(B)\eqdef\dist\bigl(\mu_i,\spec(J_B)\setminus\{\mu_i\}\bigr),
 \qquad d_i(v)\eqdef d_i(v\,\mathrm{Id}).
\]
For an infinite connected graph of bounded degree with $\lambda_i>0$,
one of the two extreme potentials $v_-$ and $v_+$ minimizes $d_i(B)$
over all $B$ with $\spec(B)\subset[v_-,v_+]$
(\cref{prop:inverse-gap}). On a regular tree we can also locate the
spectrum away from the cell energies. For a nonempty set $S\subset\R$
write $\Sigma(S)\eqdef\bigcup_{v\in S}\spec(J_v)$, and let $E_{J_B}$
denote the spectral resolution of $J_B$.

\begin{mainthm}[Spectral enclosure and optimal radius]\label{main:isolation}
Let $G_0=\Tk$ with $k\ge3$. If $B$ is self-adjoint and
$\spec(B)\subset S$ for a nonempty closed set $S\subset\R$, then
$\spec(J_B)\subset\Sigma(S)$. For a compact interval $I=[v_-,v_+]$ and $\spec(B)\subset I$, we have
\[
 d_i(B)\ \ge\ r_i(I)\eqdef
 \dist\bigl(\mu_i,\Sigma(I)\setminus\{\mu_i\}\bigr)
 =\min\{d_i(v_-),d_i(v_+)\}>0 .
\]
For $0<r\le r_i(I)$, the spectral projection
$E_{J_B}((\mu_i-r,\mu_i+r))$ equals $\Pi_i$.
For $I_W=\beta+WI$ with fixed $\beta\in\R$ and
$v_{\max}=\max_{v\in I}|v|>0$, we have
\[
 \lim_{W\to\infty}W\,r_i(I_W)
 =\frac{\alpha^2\psi_i(1)^2\,(k-\sk)}{v_{\max}}.
\]
\end{mainthm}

We call $r_i(I)$ the \emph{isolation radius} for $I$. The bound
$d_i(B)\ge r_i(I)$ holds uniformly for all self-adjoint $B$ with
$\spec(B)\subset I$. The enclosure allows disconnected and unbounded sets $S$. The factor
$k-\sk$ in the limit is the spectral bottom in
\eqref{eq:intro-bottom}.

\subsection{Varying cells}
The incidence description extends to cells that share an eigenvalue
provided the corresponding cell mode on each edge couples to the two
endpoints with equal strength.
Examples include arbitrary endpoint phases and varying odd cell lengths
(\cref{prop:balanced,ex:decorations}). In a radial family, increasing
the ratio of the endpoint weights destroys the common eigenspace at
a critical value. Beyond it, the eigenvalue is simple precisely when
the bounded base potential satisfies one linear constraint
(\cref{prop:radial,prop:radial-potential}).

\subsection{Contributions and related work}
The eigenspace formula in \cref{main:protected}(a) requires
neither periodicity nor boundedness of $B$. Yet when $\Ker N_i\ne\{0\}$,
boundedness of $B$ is \emph{necessary} for isolation
(\cref{main:geometry}). Under signed
edge expansion, \cref{prop:inverse-gap} reduces the minimization of
the isolation distance to a choice between two constant potentials,
even when the vertex degrees vary.
On regular trees we extend the cubic-tree projection formula
of Strichartz and Teplyaev \cite{ST12} to every $k\ge3$
(\cref{main:protected}(b)). The spectral enclosure in
\cref{main:isolation} also covers disconnected and unbounded sets
of potential values.
Table~\ref{tab:scope} summarizes the hypotheses.

\par\smallskip\noindent\textit{Decorations and spectral reduction.}\enspace
Edge decorations occur in spectral decimation and analysis on fractals
\cite{FS92,MT03,MBOT23,RT82,ST12}, in quantum graphs
\cite{Cattaneo97,Kuchment05,Pankrashkin06} and in constructions of
spectral gaps \cite{Kuchment05,SA00}. For equilateral metric graphs
the Dirichlet eigenvalues of an edge are exceptional in the reduction
to the vertex Laplacian \cite{Cattaneo97,Pankrashkin06}. Here the
same distinction separates the incidence equation from Schur reduction.
For a decoration attached at one vertex, Schenker and Aizenman
\cite[Proposition~3.1]{SA00} obtain a rational spectral identity under
a cyclicity hypothesis.

\par\smallskip\noindent\textit{Periodic graphs and flat bands.}\enspace
Incidence kernels yield flat bands in line graphs and decorated
lattices \cite{HS04,KFSH20,Mielke91,Shirai00,Sutherland86}.
The kagome lattice, for instance, is the line graph of the hexagonal
lattice. Among the eleven Archimedean tilings, Peyerimhoff and
T\"aufer \cite{PT21} find square-summable Laplacian eigenfunctions
only on the kagome and $(3.12^2)$ tilings, generated by modes on
hexagons and dodecagons, respectively. For covering graphs and
estimates of spectral bands on periodic graphs, see
\cite{HN09,KS14}.

For a finite-range periodic operator on a graph with a free
cocompact $\Z^d$-action, the compactly supported eigenfunctions
span a dense subspace of each eigenspace
\cite[Theorem~8]{Kuchment05}. For their structure and the occurrence
of flat bands, see \cite{BWB08,RY19,SY23}. Under the amenability
and equivariance hypotheses of \cite{LV09}, jumps of the integrated
density of states likewise come from compactly supported
eigenfunctions.

Persistence depends on which parameters vary. On a connected
$\Z^d$-periodic graph, Faust and Liu \cite[Theorem~2.4]{FL25}
exclude flat bands outside a proper algebraic set of periodic edge
weights and vertex potentials. For fixed edge weights with connected
support, Faust and Kachkovskiy \cite[Theorem~1.4]{FK25} obtain
generic absence by varying the potential on all vertex orbits.
For related questions on generic dispersion relations, see
\cite{DKS20}. Here the cells and their couplings stay fixed.
Varying $B$ changes the operator only on the base, where every
vector in $U_i\Ker N_i$ vanishes. This explains persistence even
for nonperiodic $B$. Potentials on the inserted vertices can destroy
the common eigenvalue (\cref{rem:shift}).

\par\smallskip\noindent\textit{Trees.}\enspace
For $k=3$ the projection onto the incidence kernel recovers
the tight frame of Strichartz and Teplyaev
\cite[Lemma~4.1 and Theorems~4.5--4.6]{ST12}. Transporting this
projection by $U_i$ gives the local spectral masses at $\mu_i$
(\cref{rem:ST,cor:tree-persistence,prop:eigenprojection}).
When the base potential is constant, periodic tree theory
\cite{Aomoto91,ABS20,BGM22} gives an independent count of the
density-of-states atoms (\cref{rem:aomoto}).
The result on purely absolutely continuous spectrum in
\cite[Section~2, assumption~(M1)]{KLWdet13} requires a positive
diagonal in the substitution matrix. The subdivided tree has finite
cone type but fails this diagonal condition. For the analogous point-spectrum question
on periodic quantum trees, see \cite{BreuerLevi26}.

\par\smallskip\noindent\textit{Variations of the model.}\enspace
The diamond-octagon lattice \cite{Pal18} and the diamond-dodecagon
lattice \cite{MP26} admit finitely supported eigenvectors.
We identify their cell-energy eigenspaces for unit couplings and
zero magnetic flux in \cref{prop:junctions} and the discussion that
follows. \Cref{ex:diamonds} shows how removing two adjacent junctions
creates a mode supported on a single cell. \Cref{prob:complete}
asks how the set of removed junctions affects decay and isolation. In a decorated diamond chain, varying a
diagonal coupling can produce both isolated and touching flat bands
\cite{TTMP25}. For magnetic flux, recursive constructions and changes
of edge weights, see \cite{KTW24,PB25,PS18} and
\cref{prop:magnetic,rem:disorder}.

\par\smallskip\noindent\textit{Random base potentials and the line.}\enspace
The common eigenspaces persist for every realization of a random
base potential. On regular trees the spectral enclosure also holds
for every realization.
Schur reduction gives an Anderson operator with energy-dependent
coupling, connecting the tree case to the work of Klein \cite{Klein98}
and Aizenman--Warzel \cite{AW13}. The companion manuscript
\cite{JacobiChains} specializes the incidence and Schur equations
to the line, where the incidence kernel is trivial. It studies
localization and the decay rates at random eigenvalues.

\begin{table}[htbp]
\centering\small
\caption{Scope of the principal deterministic statements. Equal endpoint
couplings and the fixed cell $Q$ are understood except in the last two
rows.}
\label{tab:scope}
\begin{tabular}{@{}>{\raggedright\arraybackslash}p{0.31\textwidth}>{\raggedright\arraybackslash}p{0.32\textwidth}>{\raggedright\arraybackslash}p{0.28\textwidth}@{}}
\toprule
Result & Graph and cell & Operator on $\Hil_0$\\
\midrule
Complete cell-energy eigenspaces
(\cref{thm:persistence}) & Infinite, connected, bounded degree & Any self-adjoint $B$\\[3pt]
Common reducing decomposition
(\cref{prop:reducing}) & Infinite, bounded degree & Any self-adjoint $B$\\[3pt]
Isolation when $\Ker N_i\ne0$ (\cref{thm:geometric,prop:expansion})
& Infinite, connected, bounded degree & Any self-adjoint $B$\\[3pt]
Extreme-potential bound (\cref{prop:inverse-gap})
& Infinite, connected, bounded degree, $\lambda_i>0$ & $\spec(B)\subset [v_-,v_+]$\\[3pt]
Junction interactions (\cref{prop:junctions})
& Infinite, connected, bounded degree, $m\ge2$, $\alpha=1$ & Bounded self-adjoint $K$, boundedly invertible for isolation\\[3pt]
Explicit projection and local masses
(\cref{prop:projection,prop:cell}) & $\Tk$, $k\ge3$ & Any self-adjoint $B$\\[3pt]
Schur reduction
(\cref{prop:schur,cor:criterion}) & Infinite $k$-regular graph, $k\ge2$ & Any self-adjoint $B$\\[3pt]
Enclosure and optimal radius
(\cref{thm:inclusion,cor:isolation,prop:radius}) & $\Tk$, $k\ge3$ & Self-adjoint $B$ for enclosure, bounded for a positive radius\\[3pt]
Balanced decorations
(\cref{prop:balanced}) & Infinite, connected, bounded degree;
$\Tk$, $k\ge3$, with $\inf_e t_e>0$ for the kernel description & Any self-adjoint $B$\\[3pt]
Gauge, interface, and radial variants
(\cref{prop:bounded-gauge,prop:interface,prop:radial,prop:radial-potential}) & The line and regular trees, as stated & Potentials or self-adjoint $B$, as stated\\
\bottomrule
\end{tabular}
\end{table}

\FloatBarrier
\Needspace{6\baselineskip}
\subsection{Structure of the paper}
After the preliminaries in \cref{sec:prelim}, we prove persistence
and isolation on general graphs in \cref{sec:protected}.
\Cref{sec:tree} treats projections and spectral measures on trees.
\Cref{sec:reduction-spectra} gives the Schur reduction, spectral
enclosures and asymptotics of the isolation radius. We consider varying cells in
\cref{sec:variants} and conclude with open problems in \cref{sec:program}.

\section{The operator and the cell eigenvectors}\label{sec:prelim}

\subsection{Notation}
Inner products are conjugate-linear in the first argument. We use $E$ for a real
spectral parameter and $z$ for a complex one. Our resolvent convention is
\[
 G_H(z;u,v)=\ip{\delta_u}{(H-z)^{-1}\delta_v},\qquad
 \rho(H)=\C\setminus\spec(H).
\]
For self-adjoint $H$, diagonal Green functions have positive imaginary part when
$\Imag z>0$.

Two quantities used below are
\[
 w_i=\psi_i(1)^2,\qquad p=1+\frac{km}{2}.
\]
The last quantity is the weighted cell normalization used in
\cref{prop:cell}; it need not be an integer.

\subsection{The graph and the cell}\label{sec:setting}
Let $G_0=(V_0,E_0)$ be a connected simple graph with countably many vertices
and degrees bounded by $d_{\max}<\infty$.  Fix an orientation, writing each edge as $e=(u_e,w_e)$.
On $\Tk$, let $V_0=V_+\sqcup V_-$ be the bipartition of the tree.
Each edge joins the two classes, and we orient it from $V_+$ to $V_-$.  The \emph{$m$-subdivision}
replaces each edge $e$ by the path $u_e\sim(e,1)\sim(e,2)\sim\dots\sim(e,m)\sim w_e$, with
disjoint inserted vertices for distinct edges.

\begin{figure}[htbp]
\centering
\includegraphics[width=344.46512pt,height=136.00856pt]{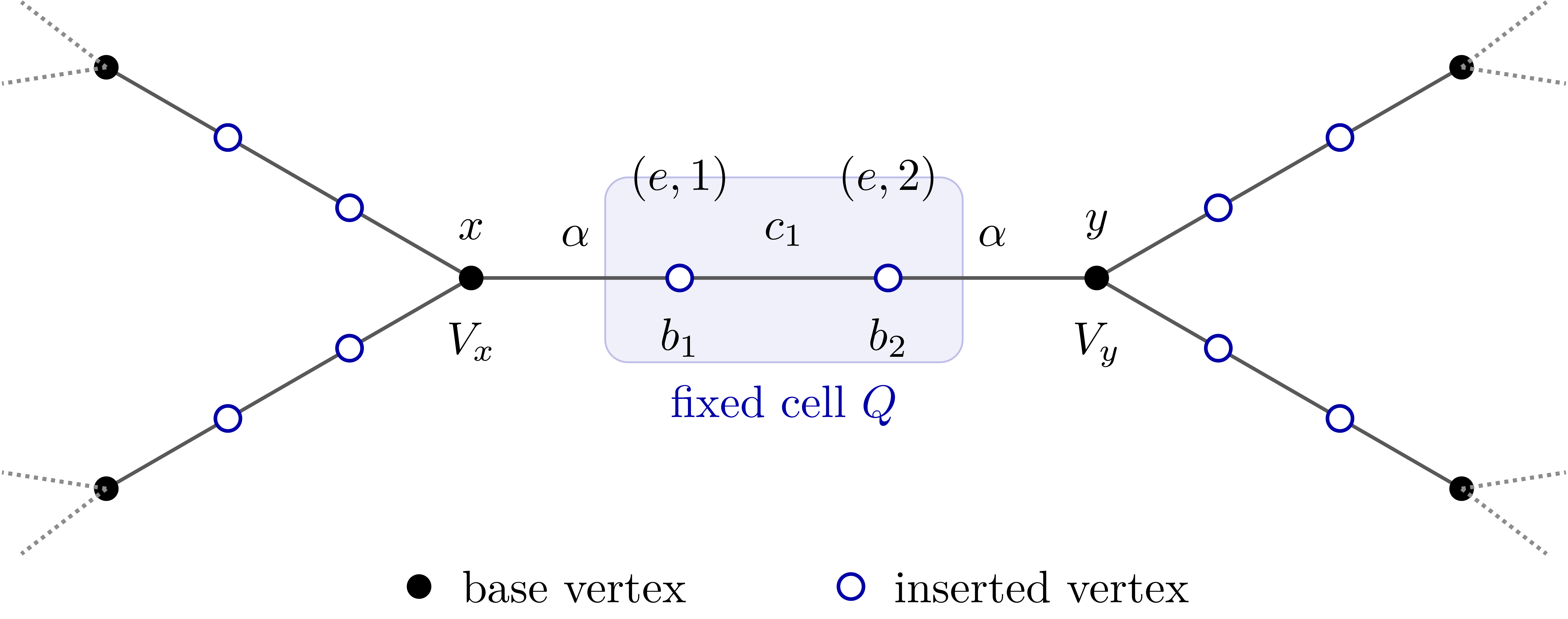}
\caption{Edge substitution on the cubic tree with a two-site cell.
Filled vertices are base vertices; open vertices carry $Q$.
The drawing shows the fixed coupling $X$; a nonlocal $B$ may also
couple distant base vertices.}
\label{fig:decorated-edge}
\end{figure}

Figure~\ref{fig:decorated-edge} distinguishes the base vertices
from the inserted coordinates. The base operator acts only on the former.
On an infinite base, every eigenvector at a cell energy vanishes there.

\begin{assumption}[The cell]\label{ass:Q}
$Q$ is a real $m\times m$ Jacobi matrix with diagonal entries $b_1,\dots,b_m$ and off-diagonal entries
$c_1,\dots,c_{m-1}>0$, and it is \emph{reflection symmetric}: $b_a=b_{m+1-a}$ and $c_a=c_{m-a}$.
Equivalently, $Q$ commutes with reversal of the coordinate order.  For $m=1$ the assumption just says $Q=[b_1]$.
Put
\[
 c_Q=\prod_{a=1}^{m-1}c_a,
\]
where an empty product is one.
\end{assumption}

The following facts are standard for finite Jacobi matrices; see,
for example, \cite{Teschl00}. We include the proof to identify the
endpoint parities $\eps_i$ and the corner entries used
in the endpoint identities of \cref{lem:R}.

\begin{lemma}[Finite-cell facts]\label{lem:chain}
The eigenvalues of $Q$ are simple; we write them $\mu_1>\dots>\mu_m$.  Each has a real normalized
eigenvector $\psi_i$ with
\[
\psi_i(1)>0,\qquad \psi_i(m)=\eps_i\psi_i(1),\qquad \eps_i=(-1)^{i-1}.
\]
Moreover, the Moore--Penrose pseudoinverse $Q_i^+\eqdef(Q-\mu_i)^+$
\cite{Penrose55}, which inverts $Q-\mu_i$ on $\psi_i^\perp$ and vanishes on
$\operatorname{span}\{\psi_i\}$, is reflection symmetric.
The \emph{corner entries}, indexed by the two endpoints $1,m$, satisfy
\[
\begin{aligned}
 g_i^+&\eqdef(Q_i^+)_{11}=(Q_i^+)_{mm}
          =\sum_{j\ne i}\frac{\psi_j(1)^2}{\mu_j-\mu_i},\\
 h_i^+&\eqdef(Q_i^+)_{1m}=(Q_i^+)_{m1}
          =\sum_{j\ne i}\frac{\eps_j\psi_j(1)^2}{\mu_j-\mu_i}.
\end{aligned}
\]
For $m=1$, the two endpoint labels coincide, all four corner positions
refer to the same entry, and $g_1^+=h_1^+=0$.
\end{lemma}

\begin{proof}
For $m=1$ the assertions hold with $\eps_1=1$ and $Q_1^+=0$. Assume $m\ge2$.

The eigenvalue equation determines the coordinates successively:
\[
\begin{aligned}
c_1\psi(2)&=(\mu-b_1)\psi(1),\\
c_a\psi(a+1)&=(\mu-b_a)\psi(a)-c_{a-1}\psi(a-1),
                 &&2\le a\le m-1.
\end{aligned}
\]
Every $c_a$ is nonzero. Thus $\psi(1)$ determines $\psi$, and $\psi(1)=0$ forces $\psi=0$.
Each eigenspace has dimension one; since $Q$ is real symmetric, each eigenvalue is simple.

Reflection symmetry puts the reversed vector in the eigenspace of $\mu_i$.
Simplicity therefore gives
\[
 \psi_i(m+1-a)=\eps_i\psi_i(a)\quad(1\le a\le m),
 \qquad \eps_i^2=1.
\]
In particular, $\psi_i(m)=\eps_i\psi_i(1)$.
The last coordinate is therefore nonzero as well. To determine the
sign, put $p_Q(z)=\det(zI-Q)$. The endpoint cofactor gives
$(zI-Q)^{-1}_{1m}=c_Q/p_Q(z)$. Taking residues at $\mu_i$ yields
\[
 \psi_i(1)\psi_i(m)=\frac{c_Q}{p_Q'(\mu_i)},\qquad
 p_Q'(\mu_i)=\prod_{j\ne i}(\mu_i-\mu_j).
\]
The product has exactly $i-1$ negative factors, so
$\eps_i=(-1)^{i-1}$. We choose the sign of $\psi_i$ so that
$\psi_i(1)>0$.

The spectral resolution gives
\[
 Q_i^+
 =\sum_{j\ne i}\frac{\psi_j\psi_j^{\mathsf T}}{\mu_j-\mu_i}.
\]
Every rank-one projection $\psi_j\psi_j^{\mathsf T}$ commutes with
coordinate reversal, so $Q_i^+$ is reflection symmetric.
Evaluating this formula at the four corners, and using the endpoint parity,
gives the stated expressions for $g_i^+$ and $h_i^+$.
\end{proof}

\subsection{The block operator and its domain}\label{sec:operators}
The separation into base and inserted coordinates gives
\[
 \Hil_0=\ell^2(V_0),\qquad
 \Hil_1=\bigoplus_{e\in E_0}\C^m,\qquad
 \Hil=\Hil_0\oplus\Hil_1.
\]
All spaces use counting measure. We write a vector in $\Hil$ as
$(f,\eta)$, with $f\in\Hil_0$ and $\eta=(\eta_e)_{e\in E_0}\in\Hil_1$. The coupling from base vertices to inserted cells is
\[
 (Xf)_e=\alpha\bigl(f(u_e)\mathbf e_1+f(w_e)\mathbf e_m\bigr),\qquad\alpha>0.
\]
For $m=1$, both terms occupy the same coordinate. In either case,
\[
\begin{aligned}
 \norm{Xf}^2
 &\le2\alpha^2\sum_e\bigl(|f(u_e)|^2+|f(w_e)|^2\bigr)\\
 &=2\alpha^2\sum_x\deg(x)|f(x)|^2
 \le2\alpha^2d_{\max}\norm f^2.
\end{aligned}
\]
Thus the coupling is bounded. Its adjoint collects the endpoint
contributions at each base vertex:
\begin{equation}\label{eq:Xstar}
(X^*\eta)(x)=\alpha\sum_{e:\,u_e=x}\eta_e(1)+\alpha\sum_{e:\,w_e=x}\eta_e(m).
\end{equation}
For a self-adjoint operator $B$ on $\Hil_0$ with domain $\Dom(B)$ put
\begin{equation}\label{eq:JB}
J_B=\begin{pmatrix} B & X^*\\ X & {D}\end{pmatrix},\qquad {D}=\bigoplus_{e\in E_0}Q,\qquad
\Dom(J_B)=\Dom(B)\oplus\Hil_1 .
\end{equation}
For a real potential $V$, multiplication is defined on the maximal domain
\[
 \Dom(M_V)=\left\{f\in\ell^2(V_0):
                    \sum_x|V_xf(x)|^2<\infty\right\},\qquad
 J_V\eqdef J_{M_V}.
\]
We write $J_v$ for a constant potential and $V=\beta+W\omega$ for a random one.
When a complex constant $v$ is explicitly allowed, the same block formula defines
a bounded, generally non-self-adjoint operator. The Schur factorization below also applies to this extension.

\begin{lemma}[Self-adjointness]\label{lem:sa}
The operator in \eqref{eq:JB} is self-adjoint on $\Dom(B)\oplus\Hil_1$. If $B=M_V$, the finitely supported vectors form a core.
\end{lemma}

\begin{proof}
Put
\[
 \mathcal X=\begin{pmatrix}0&X^*\\X&0\end{pmatrix},\qquad
 J_B=(B\oplus D)+\mathcal X .
\]
The direct sum $B\oplus D$ is self-adjoint on $\Dom(B)\oplus\Hil_1$.
The coupling estimate above makes $\mathcal X$ bounded and self-adjoint.
The bounded perturbation theorem
therefore gives self-adjointness on the same domain
\cite[Theorem~X.12]{RS2}.

For $B=M_V$, choose finite sets $F_n\uparrow V_0$ and put
$f_n=\one_{F_n}f$. For every $f\in\Dom(M_V)$,
\[
 \norm{f-f_n}^2+\norm{M_V(f-f_n)}^2
 =\sum_{x\notin F_n}(1+|V_x|^2)|f(x)|^2\longrightarrow0.
\]
Finite-support truncation also approximates the inserted component, since
$D$ is bounded. Hence finite-support vectors form a core for $B\oplus D$, and the
bounded perturbation $\mathcal X$ preserves that core.
\end{proof}

All incidence eigenvectors have zero base component and therefore belong
to every domain $\Dom(B)\oplus\Hil_1$, including those of unbounded base operators.

\section{Persistence and isolation on general graphs}\label{sec:protected}
At a cell energy, the equation inside each edge can be solved only when
its forcing is orthogonal to the cell eigenvector. This endpoint relation
eliminates the base component on an infinite connected graph and leaves
an incidence equation on the edges. In \cref{sec:geometric} we use the
same endpoint relation with a nonzero right-hand side to decide isolation.

\subsection{The compatibility equation}\label{sec:persistence}

Let $G_0$ be infinite and connected, with bounded degree as in
\cref{sec:setting}, and fix an orientation.
For each $i$ define the \emph{$\eps_i$-signed incidence operator}
\[
(N_ic)(x)=\sum_{e:\,u_e=x}c_e+\eps_i\sum_{e:\,w_e=x}c_e,\qquad c\in\ell^2(E_0),
\]
and the map $U_i:\ell^2(E_0)\to\Hil$, $U_ic=(0,(c_e\psi_i)_{e\in E_0})$, which is an isometry because
$\norm{U_ic}^2=\sum_e\abs{c_e}^2\norm{\psi_i}^2$.

\begin{theorem}[Persistence]\label{thm:persistence}
Let $G_0$ be an infinite connected graph of bounded degree with any orientation, let $Q$ satisfy
\cref{ass:Q}, and let $\alpha>0$.  Then for every self-adjoint operator $B$ on $\ell^2(V_0)$ and every
$i\in\{1,\dots,m\}$,
\[
\Ker(J_B-\mu_i)=U_i\Ker N_i .
\]
In particular, neither the eigenspace of $J_B$ at $\mu_i$ nor the orthogonal projection onto it depends
on $B$.
\end{theorem}

\begin{proof}
For $c\in\Ker N_i$, the vector $U_ic$ has zero base component and
belongs to every domain $\Dom(J_B)$. Its cell equation is
$Q(c_e\psi_i)=\mu_i c_e\psi_i$, and by \eqref{eq:Xstar} its base equation is
$X^*(c_e\psi_i)_e=\alpha\psi_i(1)N_ic=0$.
Conversely, if $J_B(f,\eta)=\mu_i(f,\eta)$, then
\begin{equation}\label{eq:chain-eq}
 (Q-\mu_i)\eta_e=-\alpha\bigl(f(u_e)\mathbf e_1+f(w_e)\mathbf e_m\bigr).
\end{equation}
Pairing \eqref{eq:chain-eq} with $\psi_i$ and using $\psi_i(1)\ne0$ yields
\begin{equation}\label{eq:compat}
 f(w_e)=-\eps_i f(u_e).
\end{equation}
We call \eqref{eq:compat} the \emph{endpoint compatibility relation}.
Thus $|f|$ is constant on the infinite connected base, and
$f\in\ell^2(V_0)$ forces $f=0$. Simplicity gives
$\eta_e=c_e\psi_i$ with $\sum_e|c_e|^2=\sum_e\|\eta_e\|^2<\infty$.
The base equation is now $\alpha\psi_i(1)N_ic=0$, proving the reverse
inclusion.
\end{proof}

The eigenspaces just found reduce $J_B$, and the remaining subspace
is generated by the base vertices.

\begin{proposition}[A common reducing decomposition]\label{prop:reducing}
Let $G_0$ be any countably infinite graph of bounded degree with the fixed
cell $Q$ and equal endpoint couplings. Put
$\cF_i=U_i\Ker N_i$ and $\cF=\bigoplus_i\cF_i$, using the signed incidence
operators of \cref{sec:persistence}, and let $\Pi_i$ be the orthogonal
projection onto $\cF_i$. For every self-adjoint $B$, the
subspace $\cF$ reduces $J_B$, and
\[
J_B=\Bigl(\bigoplus_{i=1}^m\mu_i\,I_{\cF_i}\Bigr)\oplus J_B^\perp,\qquad
J_B^\perp\eqdef J_B|_{\cF^\perp\cap\Dom(J_B)} .
\]
Moreover, let $\cC_B$ be the smallest closed subspace that reduces $J_B$ and contains every $\delta_x$,
$x\in V_0$; equivalently, $\cC_B$ is the closed linear span of
$\{F(J_B)\delta_x:x\in V_0,\ F \text{ bounded Borel}\}$.  Then $\cC_B=\cF^\perp$.
\end{proposition}

\begin{proof}
\proofstep{The common reducing subspace}
For $g\in\Dom(J_B)$ and $h\in\cF_i$, self-adjointness gives
\[
 \ip{J_Bg}h=\ip g{J_Bh}=\mu_i\ip gh.
\]
Consequently
\[
 \Pi_iJ_Bg=\mu_i\Pi_ig=J_B\Pi_ig,
 \qquad \Pi_ig\in\cF_i\subset\Dom(J_B).
\]
Thus each $\cF_i$, and their finite orthogonal sum $\cF$, reduces $J_B$.
Since every base vector is orthogonal to $\cF$, we have
$\cC_B\subset\cF^\perp$.

\proofstep{The subspace generated by the base vertices}
Take $h\in\cC_B^\perp$. Then $h=(0,\eta)$, so it belongs to
$\Dom(J_B)$ even if $B$ is unbounded. Since $\cC_B^\perp$ reduces $J_B$,
the vector $J_Bh=(X^*\eta,D\eta)$ again has zero base coordinate.
Induction therefore gives
\[
 h\in\Dom(J_B^j),\qquad J_B^jh=(0,D^j\eta)\in\cC_B^\perp,
 \qquad X^*D^j\eta=0\quad(j=0,1,\ldots).
\]
The characteristic polynomial $p_Q(t)=\prod_j(t-\mu_j)$ annihilates $D$.
Then $p_Q(J_B)h=(0,p_Q(D)\eta)=0$. For the scalar spectral measure
$\mathsf s_h(\Omega)=\ip{h}{E_{J_B}(\Omega)h}$, the spectral theorem gives
\[
 \int_{\R}|p_Q(E)|^2\,\mathrm d\mathsf s_h(E)=0,
\]
so the spectral measure of $h$ is supported on $\spec(Q)$.

\proofstep{Separation of the cell energies}
For the Lagrange polynomials
\[
 \Lambda_i(t)=\prod_{j\ne i}\frac{t-\mu_j}{\mu_i-\mu_j},
 \qquad \Lambda_i(Q)=\psi_i\psi_i^{\mathsf T},\qquad \sum_i \Lambda_i(Q)=I,
\]
the polynomial-calculus vector agrees with a bounded spectral projection:
\[
 h^{(i)}=\Lambda_i(J_B)h=E_{J_B}(\{\mu_i\})h
       =(0,\Lambda_i(D)\eta)\in\cC_B^\perp.
\]
The identity $p_Q(D)=0$ also gives $D\Lambda_i(D)=\mu_i \Lambda_i(D)$.
Together with $X^*\Lambda_i(D)\eta=0$, this yields
$J_Bh^{(i)}=\mu_i h^{(i)}$. Write $h^{(i)}=U_ic^{(i)}$. Since
$X^*(c_e^{(i)}\psi_i)_e=\alpha\psi_i(1)N_ic^{(i)}=0$, we have
$h^{(i)}\in\cF_i$. Finally $h=\sum_i h^{(i)}$, hence
$\cC_B^\perp\subset\cF$ and $\cC_B=\cF^\perp$.
\end{proof}

Together, \cref{thm:persistence,prop:reducing} prove part~\textup{(a)}
of \cref{main:protected}.

\subsection{Isolation and the geometry of the base}\label{sec:geometric}
The homogeneous endpoint equation in \cref{thm:persistence} determines
the eigenspace. To test isolation we solve the same equation with
prescribed data. We remove only $\cF_i$, retaining the eigenspaces
at the other cell energies. Set
\[
 H_{B,i}\eqdef J_B\big|_{\Dom(J_B)\cap\cF_i^\perp}
 \quad\text{on }\cF_i^\perp .
\]
By \cref{thm:persistence,prop:reducing}, $H_{B,i}$ is self-adjoint
and $\mu_i$ is not an eigenvalue of $H_{B,i}$.

For $1\le j\le m$, put $\mathcal M_j\eqdef(\Ker N_j)^\perp\subset
\ell^2(E_0)$ and define $Y_j\colon\Hil_0\to\ell^2(E_0)$ by
\[
 Y_j\eqdef\alpha\psi_j(1)N_j^*,\qquad
 (Y_jf)_e=\ip{\psi_j}{(Xf)_e}
 =\alpha\psi_j(1)\bigl(f(u_e)+\eps_j f(w_e)\bigr).
\]
By \eqref{eq:compat}, $Y_j$ is injective. Since $Y_j$ is a nonzero
multiple of $N_j^*$, its range is contained in $\mathcal M_j$ and
is dense there. Using
$(N_j^*f)_e=f(u_e)+\eps_jf(w_e)$ and summing over the edges at $x$, we obtain
\[
 (N_jN_j^*f)(x)=\deg(x)f(x)+\eps_j\sum_{y\sim x}f(y).
\]
In particular, with $\lambda_i$ as in \eqref{eq:intro-bottom},
\begin{equation}\label{eq:lower-Y}
 \inf_{\norm f=1}\norm{Y_if}^2=\alpha^2 w_i\lambda_i.
\end{equation}

\begin{theorem}[Isolation at a cell energy]\label{thm:geometric}
Let $G_0$ be an infinite connected graph of bounded degree. Assume the
fixed cell of \cref{ass:Q} and equal endpoint couplings $\alpha>0$.
For every self-adjoint $B$ on $\Hil_0$,
\[
 \mu_i\in\rho(H_{B,i})
 \quad\Longleftrightarrow\quad B\text{ is bounded and }\lambda_i>0.
\]
When these conditions hold, $\mu_i$ is an isolated eigenvalue of $J_B$
if $\Ker N_i\ne\{0\}$ and belongs to $\rho(J_B)$ otherwise.
If either condition fails, $\mu_i$ is an accumulation point of
$\spec(J_B)$.
\end{theorem}

\begin{proof}
Expand each cell coordinate in the orthonormal basis
$\{\psi_1,\ldots,\psi_m\}$. Thus a vector in $\cF_i^\perp$ has the form
$(f,0)+\sum_j U_jc^{(j)}$ with $c^{(i)}\in\mathcal M_i$ and
$c^{(j)}\in\ell^2(E_0)$ for $j\ne i$. For data $(u,0)+\sum_j U_jv_j$
in the same space, the equation for $H_{B,i}-\mu_i$ is
\begin{equation}\label{eq:solve-cell}
 \begin{aligned}
 Y_if&=v_i,\\
 (\mu_j-\mu_i)c^{(j)}&=v_j-Y_jf \qquad(j\ne i),\\
 Y_i^*c^{(i)}&=u-(B-\mu_i)f-\sum_{j\ne i}Y_j^*c^{(j)} ,
 \end{aligned}
 \qquad f\in\Dom(B).
\end{equation}

\proofstep{Necessity}
If $H_{B,i}-\mu_i$ is onto, the first equation can be solved for
every $v_i\in\mathcal M_i$. Consequently
\[
 \mathcal M_i=Y_i\Dom(B)\subseteq\Ran Y_i\subseteq\mathcal M_i.
\]
Thus $Y_i$ is an injective bounded map onto the closed space
$\mathcal M_i$. Its inverse is bounded, so
$\norm f\le\norm{Y_i^{-1}}\norm{Y_if}$ for every $f\in\Hil_0$.
By \eqref{eq:lower-Y} this gives $\lambda_i>0$. Moreover,
for each $f\in\Hil_0$ there is a $g\in\Dom(B)$ with $Y_if=Y_ig$.
Injectivity gives $f=g$, whence $\Dom(B)=\Hil_0$. The closed graph
theorem now implies that $B$ is bounded.

\proofstep{Sufficiency}
If $\lambda_i>0$, then $Y_i$ is bounded below and its range is
$\mathcal M_i$. Write $\mathcal T_i\colon\mathcal M_i\to\Hil_0$
for the inverse of $Y_i$ on its range.
The restriction of $Y_i^*$ to $\mathcal M_i$ has inverse $\mathcal T_i^*$.
Solve \eqref{eq:solve-cell} in the indicated order. First $f=\mathcal T_iv_i$,
then the second line determines each $c^{(j)}$ for $j\ne i$ by simplicity
of the cell spectrum. Since $B$ is bounded, the last right-hand side
is defined for every such $f$, and applying $\mathcal T_i^*$ determines $c^{(i)}$.
The solution is unique and each step is bounded, including when
$m=1$ and the middle equation is absent.

Finally, an isolated point of the spectrum of a self-adjoint operator
is an eigenvalue. Since $\Ker(H_{B,i}-\mu_i)=\{0\}$, membership in
$\spec(H_{B,i})$ implies accumulation there. Restoring $\cF_i$
gives the assertions for $J_B$.
\end{proof}

\subsubsection*{An edge boundary criterion}
On a graph with odd cycles the endpoint parity can affect isolation. For a finite nonempty $\Gamma\subset V_0$ and a choice
of signs $s:\Gamma\to\{-1,1\}$ let
\[
 b_i(\Gamma,s)\eqdef
 \#\{\{x,y\}\in E_0:x,y\in \Gamma,\ s(x)+\eps_i s(y)\ne0\}.
\]
Thus $b_i(\Gamma,s)$ counts internal edges where compatibility fails. Set
\[
 \mathfrak h_i\eqdef
 \inf_{\Gamma,s}\frac{|\partial_E \Gamma|+2b_i(\Gamma,s)}{|\Gamma|}.
\]
For $\eps_i=-1$ the resulting bounds are the discrete Cheeger
inequalities \cite{Dodziuk84,Mohar88}. For $\eps_i=1$,
$\min_s b_i(\Gamma,s)$ is the fewest edges one must remove to make
the subgraph induced by $\Gamma$ bipartite. Desai and Rao \cite{DR94}
combined this count with the edge boundary to estimate the least
signless Laplacian eigenvalue on finite graphs. Our numerator is
that of Trevisan's bipartiteness ratio \cite{Trevisan12}, with
$|\Gamma|$ in place of the degree sum in the denominator. See also
\cite{AL20,BHJ14} for signed and dual Cheeger inequalities. We include
the argument for counting measure.

\begin{proposition}[Edge expansion]\label{prop:expansion}
If $G_0$ is infinite and connected with degrees at most $d_{\max}$,
\[
 \frac{\mathfrak h_i^2}{2d_{\max}}\le \lambda_i\le 2\mathfrak h_i .
\]
If $\eps_i=-1$ or $G_0$ is bipartite, $\mathfrak h_i$ equals the usual
edge isoperimetric constant $\inf_\Gamma|\partial_E \Gamma|/|\Gamma|$.
\end{proposition}

\begin{proof}
Extend $s$ by zero off $\Gamma$. Its squared norm is $|\Gamma|$ and
$\norm{N_i^*s}^2=|\partial_E \Gamma|+4b_i(\Gamma,s)$, giving the upper bound.
For the reverse inequality take a real finitely supported $f$ and put
$\Gamma_u=\{x:|f(x)|^2>u\}$ with signs $s_u=\operatorname{sgn} f$ on $\Gamma_u$.
Integrate $|\partial_E \Gamma_u|+2b_i(\Gamma_u,s_u)$ over $u>0$, counting empty
sets as zero. An edge with endpoint values $a,b$ contributes
$|a^2-b^2|$ if the signs are compatible or $ab=0$, and
$|a^2-b^2|+2\min(a^2,b^2)=a^2+b^2$ otherwise. Both contributions
are bounded by $|a+\eps_i b|(|a|+|b|)$. Hence
\[
 \mathfrak h_i\norm f^2
 \le \sum_{\{x,y\}\in E_0}
 |f(x)+\eps_i f(y)|\bigl(|f(x)|+|f(y)|\bigr)
 \le \sqrt{2d_{\max}}\,\norm{N_i^*f}\,\norm f .
\]
Apply this bound to real and imaginary parts and use density. For
$\eps_i=-1$ constant signs give $b_i=0$. For $\eps_i=1$ on a bipartite
graph the two vertex classes give the required opposite signs.
\end{proof}

Together, \cref{thm:geometric,prop:expansion} prove \cref{main:geometry}.

\subsection{The inverse at a cell energy}
We now compare base operators whose spectra lie in the same compact
interval. In \eqref{eq:solve-cell} the base operator enters only the
last equation. This gives an affine formula for the inverse.

\begin{proposition}[Dependence of the isolation distance on the base operator]\label{prop:inverse-gap}
Let $G_0$ be an infinite connected graph of bounded degree. Assume the
fixed cell of \cref{ass:Q} and equal endpoint couplings $\alpha>0$.
Suppose $\lambda_i>0$ and $B$ is bounded and self-adjoint. Write
$\mathcal G_i(B)=(H_{B,i}-\mu_i)^{-1}$,
$\mathcal T_i=(Y_i:\Hil_0\to\mathcal M_i)^{-1}$ and
$Z_i=U_i\mathcal T_i^*:\Hil_0\to\cF_i^\perp$.
Then
\begin{equation}\label{eq:inverse-affine}
 \mathcal G_i(B)=\mathcal G_i(0)-Z_iBZ_i^*,\qquad
 \norm{Z_i}^2=\frac{1}{\alpha^2w_i\lambda_i}.
\end{equation}
If $\spec(B)\subset I=[v_-,v_+]$, then
\begin{equation}\label{eq:gap-endpoints}
 d_i(B)\ge\min\{d_i(v_-),d_i(v_+)\}.
\end{equation}
One of the two constant potentials $v_-$ and $v_+$ attains this bound.
\end{proposition}

\begin{proof}
For fixed data in \eqref{eq:solve-cell}, the only coordinate that changes
with $B$ is $c^{(i)}$. Its change from the solution for $B=0$ is
$-\mathcal T_i^*B\mathcal T_i v_i$. Since $Z_i^*$ sends the data to $\mathcal T_iv_i$, this gives
the first identity in \eqref{eq:inverse-affine}. The second follows from
\eqref{eq:lower-Y} and the isometry of $U_i$.
Writing $\mathcal G_i(v)$ for $\mathcal G_i(v\,\mathrm{Id})$, we use
$v_-\,\mathrm{Id}\le B\le v_+\,\mathrm{Id}$ to obtain
\[
 \mathcal G_i(v_+)\le \mathcal G_i(B)\le \mathcal G_i(v_-).
\]
Taking the supremum of the absolute values of the quadratic forms
over unit vectors yields
\[
 \norm{\mathcal G_i(B)}\le
 \max\{\norm{\mathcal G_i(v_-)},\norm{\mathcal G_i(v_+)}\}.
\]
Since $\spec(H_{B,i})=\spec(J_B)\setminus\{\mu_i\}$ by
\cref{thm:geometric}, we have $\norm{\mathcal G_i(B)}=1/d_i(B)$
by the spectral theorem. This proves \eqref{eq:gap-endpoints}.
\end{proof}

Thus on every infinite connected graph of bounded degree with
$\lambda_i>0$,
\[
 \inf_{\substack{B=B^*\\\spec(B)\subset I}}d_i(B)
 =\min\{d_i(v_-),d_i(v_+)\}.
\]
This formula also applies to irregular and nonbipartite bases. For scalar potentials \eqref{eq:inverse-affine}
also shows that $v\mapsto 1/d_i(v)$ is convex, since it is the norm
of an affine function of $v$.

\subsection{Cycles, lattices and complete-graph junctions}
\begin{example}[Cycles and the cubic lattice]\label{ex:other-bases}
Cycles can give rise to finitely supported eigenvectors. For $\eps_i=-1$, $N_i$ is the oriented
boundary operator, and a consistently signed circulation around any cycle lies
in its kernel. For $\eps_i=1$, alternating signs around an even cycle give a
kernel vector. A pair of disjoint odd cycles joined by a path also supports such
a vector. Alternate unit coefficients around each cycle, leaving the
two equal coefficients at the junction. Along the path alternate
coefficients of magnitude two, choosing the signs on the second cycle
to cancel the last path coefficient.

A single odd cycle with tree branches has no nonzero finitely supported
unsigned-incidence mode. Removing leaves reduces such a mode to alternating
values on the odd cycle, which must vanish. Infinite branches may nevertheless
support square-summable flows.

On $\Z^d$ the boxes $\Gamma_n=[-n,n]^d\cap\Z^d$ satisfy
$|\partial_E\Gamma_n|/|\Gamma_n|=2d/(2n+1)$. By
\cref{prop:expansion}, $\lambda_i=0$ for both parities. If $d\ge2$,
disjoint translates of a unit square give infinitely many orthogonal
modes at each cell energy. Thus every cell energy is a nonisolated
flat band for every self-adjoint $B$ by \cref{thm:geometric}. For
the line-graph counterpart see \cite{KFSH20}. On $\Z$ the incidence
equation forces the edge amplitudes to have constant modulus, so
$\Ker N_i=\{0\}$. Each cell energy then belongs to the continuous
spectrum.
\end{example}

\begin{example}[The extended Lieb lattice]\label{ex:extended-lieb}
Orient each edge of $\Z^2$ in the positive coordinate direction and
insert two vertices into it. With $c=c_1>0$, take
\[
 Q=\begin{pmatrix}0&c\\ c&0\end{pmatrix},
 \qquad \psi_\pm=2^{-1/2}(1,\pm1)^{\mathsf T},
 \qquad \mu_\pm=\pm c.
\]
With $B=0$ and equal positive endpoint couplings this is the
nearest-neighbor model of \cite{BP19}. Write $N_\pm,U_\pm$ for the
incidence and insertion maps corresponding to $\psi_\pm$. By
\cref{thm:persistence}, for every self-adjoint $B$ on $\ell^2(\Z^2)$,
\[
 \Ker(J_B-c)=U_+\Ker N_+,\qquad
 \Ker(J_B+c)=U_-\Ker N_-.
\]
For the first space, put alternating coefficients $1,-1,1,-1$ on
the boundary of a unit square and zero elsewhere. For the second,
traverse the boundary once, assigning $1$ to edges traversed with
their orientation and $-1$ to the others. In either case the two
contributions at each corner cancel. Disjoint translates give
infinitely many mutually orthogonal eigenvectors.

To compute the spectral masses, identify an edge function with its
horizontal and vertical components. Under the Fourier transform
$N_\pm$ has row symbol
\[
 n_\pm(\theta)=(1\pm e^{-i\theta_1},1\pm e^{-i\theta_2}).
\]
Except at one point of the torus, the projection onto its kernel
has trace one. Interchanging the two coordinates interchanges the
diagonal entries, so their integrals against normalized Haar measure
are both $1/2$. Thus the projection onto $\Ker N_\pm$ has diagonal
$1/2$ at every edge. Since $|\psi_\pm(a)|^2=1/2$ for $a=1,2$,
the spectral measure at each inserted vertex assigns mass $1/4$
to each of $c$ and $-c$. Both masses vanish at every
base vertex. Only the incidence operator was Fourier transformed,
so no periodicity of $B$ is required. The multiplier for $N_\pm N_\pm^*$ is
$\norm{n_\pm(\theta)}^2$. For either sign this continuous function
vanishes at one point, so its essential infimum is zero. By
\cref{thm:geometric}, neither flat band is isolated for any $B$.
\end{example}

\Needspace{14\baselineskip}
\begin{example}[A chain of triangles]\label{ex:parity}
Attach two new vertices to each $n\in\Z$ and join them to each other
and to $n$. Use this graph as the base for a two-site Jacobi cell.
A segment of consecutive triangles has only two boundary edges, so
$\lambda_2=0$ for the antisymmetric mode. In contrast, the signless
Laplacian of each triangle has eigenvalues $1,1,4$. Summing the triangle
forms and discarding the nonnegative contributions of the connecting
edges gives $\lambda_1\ge1$ for the symmetric mode. Both
incidence kernels are infinite dimensional. To see this, define
$c^{(1)}$ and $c^{(2)}$ by the following edge coefficients, with
zero on unmarked edges.
\[
\begin{tikzpicture}[baseline=(current bounding box.center),font=\small,point/.style={circle,fill=FBInk,inner sep=1.65pt},
 active/.style={line width=1.1pt,FBBlue},neg/.style={line width=1.1pt,FBOrange},
 flow/.style={active,-{Stealth[length=5pt,width=4pt]},shorten >=2pt}]
\foreach \shift in {0,6.3}{
 \begin{scope}[xshift=\shift cm]
 \draw[FBMuted] (-2.45,0)--(2.45,0);
 \foreach \x in {-1.18,1.18}{
 \draw[FBMuted] (\x,0)--++(-.72,1.14)--++(1.44,0)--cycle;}
 \node[FBGray] at (-2.69,0) {$\cdots$};
 \node[FBGray] at (2.69,0) {$\cdots$};
 \end{scope}}
\foreach \x in {-1.18,1.18}{
 \draw[active] (\x-.72,1.14)--node[left=1pt] {$1$}(\x,0)
 --node[right=1pt] {$1$}(\x+.72,1.14);
 \draw[neg] (\x-.72,1.14)--node[above] {$-1$}(\x+.72,1.14);}
\draw[neg] (-1.18,0)--node[above] {$-2$}(1.18,0);
\begin{scope}[xshift=6.3cm]
 \draw[flow] (-1.18,0)--node[left=2pt] {$1$}(-1.9,1.14);
 \draw[flow] (-1.9,1.14)--node[above] {$1$}(-.46,1.14);
 \draw[flow] (-.46,1.14)--node[right=2pt] {$1$}(-1.18,0);
\end{scope}
\foreach \shift in {0,6.3}{
 \begin{scope}[xshift=\shift cm]
 \foreach \x in {-1.18,1.18}{
 \node[point] at (\x,0) {};
 \node[point] at (\x-.72,1.14) {};
 \node[point] at (\x+.72,1.14) {};}
 \end{scope}}
\node at (0,-.48) {$N_1c^{(1)}=0\quad(\eps_1=1)$};
\node at (6.3,-.48) {$N_2c^{(2)}=0\quad(\eps_2=-1)$};
\end{tikzpicture}
\]
For $\eps_1=1$ the two unit coefficients at each end of the connecting
edge cancel its coefficient $-2$. For $\eps_2=-1$ orient one triangle
cyclically and use a unit circulation. Disjoint translates of either
configuration give orthogonal modes. For bounded $B$ only the symmetric
cell energy is isolated.
\end{example}

\subsubsection*{Complete-graph junctions}
Two models without base coordinates arise by eliminating the base
variables of a decorated operator. Consider the diamond-octagon
lattice \cite{Pal18} and the diamond-dodecagon lattice \cite{MP26}.
In the physics terminology, vertices and edges are sites and bonds.
At zero magnetic flux a diagonal change of phase makes all couplings
positive (\cref{prop:magnetic}). We take each coupling equal to $1$,
including those on both diagonals of each diamond.

\begin{figure}[!htbp]
\centering
\begin{minipage}[c]{.39\linewidth}\centering
\begin{tikzpicture}[line join=round,line cap=round,
  terminal/.style={circle,fill=FBInk,inner sep=1.6pt}]
\foreach \a in {0,90,180,270}{
 \begin{scope}[rotate=\a]
  \draw[FBMuted,densely dashed] (1.23,2.27)--(1.23,1.95);
  \draw[FBMuted,densely dashed] (2.27,1.23)--(1.95,1.23);
  \draw[FBOrange,fill=FBOrangeFill,rounded corners=4pt]
   (-.68,1.06) rectangle (.68,1.40);
  \draw[FBOrange,line width=1.1pt] (-.51,1.23)--(.51,1.23);
 \end{scope}}
\foreach \x in {-1.23,1.23}{
 \foreach \y in {-1.23,1.23}{
  \begin{scope}[shift={(\x,\y)}]
   \draw[FBBlue,line width=.85pt] (-.72,0)--(0,-.72)
     --(.72,0)--(0,.72)--cycle;
   \draw[FBBlue] (-.72,0)--(.72,0);
   \draw[white,line width=2.4pt] (0,-.06)--(0,.06);
   \draw[FBBlue] (0,-.72)--(0,.72);
   \foreach \a in {0,90,180,270}\node[terminal] at (\a:.72) {};
  \end{scope}}}
\end{tikzpicture}
\end{minipage}\hspace{.045\linewidth}%
\begin{minipage}[c]{.44\linewidth}
\centering
\begin{tikzpicture}[font=\small,line cap=round]
\foreach \n/\y/\lattice in {2/1.18/octagon,3/-1.18/dodecagon}{
 \begin{scope}[shift={(0,\y)}]
  \node at (0,.61) {Cell of the diamond-\lattice\ lattice};
  \node[anchor=east] at (-.87,0) {$m=\n$};
  \begin{scope}[xshift=.69cm]
  \pgfmathsetmacro{\halfcell}{(\n-1)*.58}
  \draw[FBOrange,fill=FBOrangeFill,rounded corners=4pt]
   (-\halfcell-.17,-.17) rectangle (\halfcell+.17,.17);
  \draw[FBOrange,line width=1.1pt] (-\halfcell,0)--(\halfcell,0);
  \fill[FBInk] (-\halfcell,0) circle(1.6pt) (\halfcell,0) circle(1.6pt);
  \ifnum\n=3\fill[FBInk] (0,0) circle(1.6pt);\fi
  \end{scope}
 \end{scope}}
\end{tikzpicture}
\end{minipage}
\caption{One square of $\Z^2$ in the diamond-octagon lattice
(left). At each corner the blue edges, including both diagonals,
form the $K_4$ junction supplied by $XX^*$. Orange outlines mark the
cells of $D$. The two cell types appear on the right. Subdividing
each joining edge once turns the octagon into a dodecagon.}
\label{fig:diamond}
\end{figure}
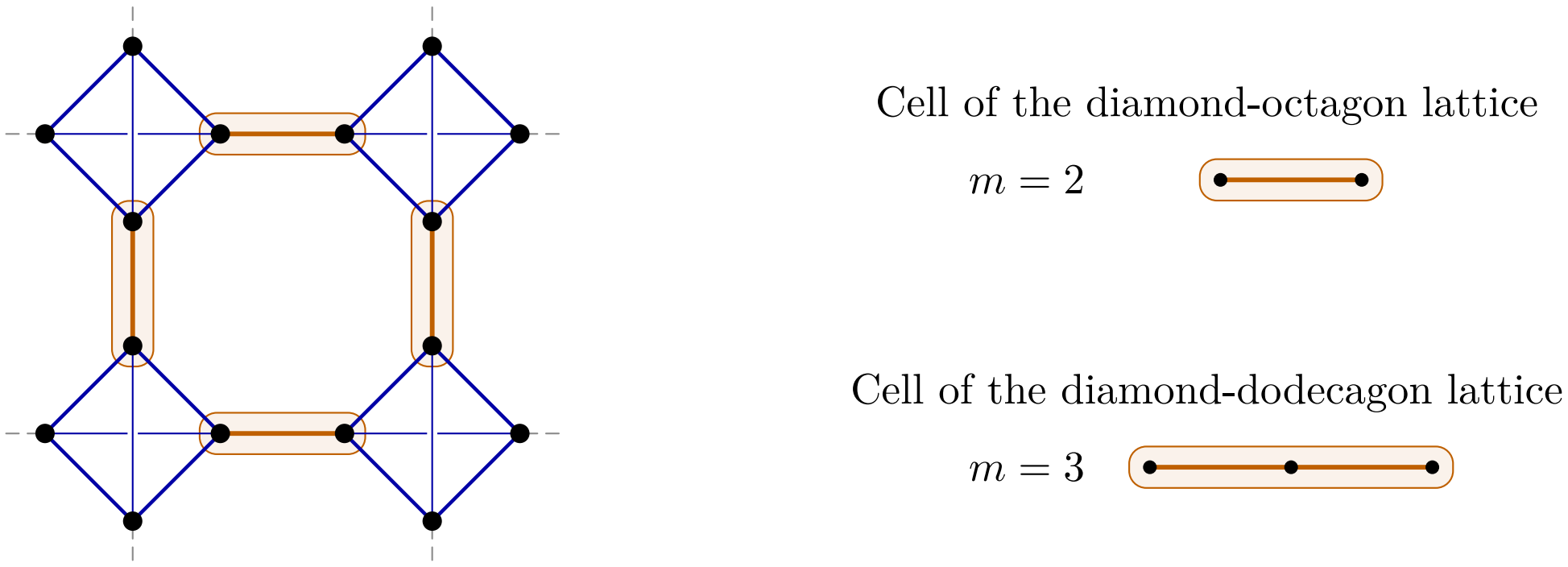

At each $x\in\Z^2$ place a complete graph on four vertices, one
for each edge incident to $x$. For every edge $\{x,y\}$ of $\Z^2$,
join its two assigned vertices either directly or through a single
additional vertex. The joining path, including its two terminals,
is a cell with $m=2$ or $m=3$ vertices, respectively.
Figure~\ref{fig:diamond} shows how the choice of cell determines
the cycle around a square of $\Z^2$.

Index the junctions by $V_0$ and take $\alpha=1$. Then $X^*$ in
\eqref{eq:Xstar} sums terminal values at each junction. The adjacency
matrix of a complete graph is the all-ones matrix minus the identity.
Thus the adjacency operator on $\Hil_1$ is $D+XX^*$, where
$D=\bigoplus_e Q^{(m)}$ and
\[
 Q^{(2)}=\begin{pmatrix}-1&1\\1&-1\end{pmatrix},\qquad
 Q^{(3)}=\begin{pmatrix}-1&1&0\\1&0&1\\0&1&-1\end{pmatrix}.
\]
Both matrices satisfy \cref{ass:Q}. Their diagonal entries $-1$
cancel the diagonal of $XX^*$ at the terminals.

A bounded self-adjoint $K$ on $\Hil_0=\ell^2(V_0)$ couples the
terminal sums through $XKX^*$. For boundedly invertible $K$, take
$B=\mu_i I-K^{-1}$. Eliminating the base coordinate in
\[
 J_B-\mu_i=\begin{pmatrix}-K^{-1}&X^*\\X&D-\mu_i\end{pmatrix}
\]
gives the Schur complement $D-\mu_i+XKX^*$ on $\Hil_1$.
In the proof of \cref{prop:junctions} we perform this elimination on
$\cF_i^\perp$ to apply the isolation criterion of \cref{thm:geometric}.
The eigenspace formula also holds for singular $K$.

\begin{proposition}[Junction interactions]\label{prop:junctions}
Let $G_0$ be infinite and connected with bounded degree, let $Q$
satisfy \cref{ass:Q} with $m\ge2$, and take $\alpha=1$. Identify
$\Hil_1$ with $\{0\}\oplus\Hil_1$, so that $U_i c=(c_e\psi_i)_e$
in these coordinates. For bounded self-adjoint $K$ on $\Hil_0$ put
$H_K=D+XKX^*$ on $\Hil_1$. Then
\[
 \Ker(H_K-\mu_i)=U_i\Ker(KN_i).
\]
If $K$ is boundedly invertible, $\mu_i$ is an accumulation point
of $\spec(H_K)$ exactly when $\lambda_i=0$. For $\lambda_i>0$
it is an isolated eigenvalue if $\Ker N_i\ne\{0\}$ and belongs to
$\rho(H_K)$ otherwise.
\end{proposition}

\begin{proof}
By \eqref{eq:Xstar}, $X^*U_i=\psi_i(1)N_i$. Applying $U_i^*$ to
$(H_K-\mu_i)\eta=0$ gives
$\psi_i(1)N_i^*KX^*\eta=0$. Since $\psi_i(1)\ne0$ and
$N_i^*$ is injective by \eqref{eq:compat}, we obtain $KX^*\eta=0$.
Hence $D\eta=\mu_i\eta$, so $\eta=U_i c$ and $KN_i c=0$.
Conversely, every such $U_i c$ solves the equation.

Suppose $K$ is boundedly invertible. Then $\Ker(H_K-\mu_i)=\cF_i$.
Since $X^*$ annihilates $\cF_i$ and $D$ acts there by $\mu_i$,
we can perform the preceding elimination on
$\Hil_0\oplus(\cF_i^\perp\cap\Hil_1)$. Thus
$H_{B,i}-\mu_i$ for $B=\mu_i I-K^{-1}$ is invertible exactly
when $(H_K-\mu_i)|_{\cF_i^\perp\cap\Hil_1}$ is invertible.
By \cref{thm:geometric} this occurs precisely when $\lambda_i>0$.
The restriction removes the entire eigenspace, so the spectral
alternatives follow from self-adjointness.
\end{proof}

For $K=I$ on $\Z^2$, the cell energies and their reflection parities are
\[
 \begin{array}{c@{\qquad}c@{\qquad}c}
 \text{Cell}&\text{Energies}&\text{Parities}\\
 Q^{(2)}&0>-2 &(+,-)\\
 Q^{(3)}&1>-1>-2 &(+,-,+)
 \end{array}
\]
On a square, use alternating coefficients for a symmetric mode
as in \cref{ex:extended-lieb} and a circulation for an antisymmetric
mode. Disjoint squares give infinite multiplicity. Since $\lambda_i=0$
for both parities by \cref{ex:other-bases}, all five flat bands are
nonisolated by \cref{prop:junctions}. The representation by $XX^*$
can fail for other diagonal couplings or nonzero flux.

\section{Incidence kernels and spectral measures on trees}\label{sec:tree}
On a tree no cycle can support a nonzero incidence vector. On $\Tk$
with $k\ge3$, branching permits cancellation by a square-summable
family of amplitudes. We compute the corresponding eigenprojections.
For general trees, \cref{rem:HD} describes the same eigenspaces
by harmonic functions of finite energy.

\subsection{The incidence kernel on a regular tree}\label{sec:incidence}

Let $G_0=\Tk$.
The unsigned incidence operator sums the coefficients of incident edges. Put
\[
 N:\ell^2(E_0)\longrightarrow\ell^2(V_0),\qquad
 (Nc)(x)=\sum_{e\ni x}c_e.
\]
Its adjoint and norm estimate are
\[
 (N^*f)(e)=f(u_e)+f(w_e),\qquad
 \norm{Nc}^2\le k\sum_x\sum_{e\ni x}|c_e|^2=2k\norm c^2.
\]
Let $A$ be the
adjacency operator of $\Tk$ and $A_L$ that of its line graph $L(\Tk)$, in which two edges are adjacent
when they share an endpoint.  We write $d(x,y)$ for the graph distance on $V_0$ and $d_L(e,e')$ for
the graph distance in $L(\Tk)$.

\begin{lemma}[Incidence identities]\label{lem:NN}
The incidence operator $N$ on $\Tk$ has the following properties.
\begin{enumerate}[(a)]
\item $NN^*=k+A$ and $N^*N=2+A_L$.
\item $\norm A\le\sk$.  Hence, for $k\ge3$, $k+A\ge k-\sk=(\sqrt q-1)^2>0$, so $k+A$ is boundedly
invertible and $N$ is onto.
\end{enumerate}
\end{lemma}

\begin{proof}
For a vertex function $f$ and an edge function $c$,
\[
\begin{aligned}
 (NN^*f)(x)&=\sum_{e\ni x}\bigl(f(x)+f(x_e)\bigr)
                =kf(x)+(Af)(x),\\
 (N^*Nc)(e)&=\sum_{x\in e}\sum_{e'\ni x}c_{e'}
                =2c_e+(A_Lc)(e).
\end{aligned}
\]
Here $x_e$ denotes the other endpoint of $e$. The diagonal coefficients
are the vertex degree $k$ and the number of endpoints $2$, respectively.

Fix an end of the tree and let $\pi(x)$ be the neighbor of $x$ toward
that end. Each vertex is the parent of exactly $q$ vertices. For
finitely supported $f$ and $t>0$,
\[
\begin{aligned}
 |\ip f{Af}|
 &\le\sum_x2|f(\pi(x))|\,|f(x)|\\
 &\le\sum_x\bigl(t|f(\pi(x))|^2+t^{-1}|f(x)|^2\bigr)\\
 &=(qt+t^{-1})\norm f^2.
\end{aligned}
\]
Choose $t=q^{-1/2}$. Density and self-adjointness give $\norm A\le\sk$.
For $k\ge3$ we obtain
\[
 NN^*=k+A\ge(k-\sk)I=(\sqrt q-1)^2I>0.
\]
Thus $NN^*$ is invertible, and $N^*(NN^*)^{-1}$ is a bounded right
inverse of $N$.
\end{proof}

By Kesten's theorem \cite{Kesten59}, $\spec(A)=[-\sk,\sk]$, and the spectral measure of $A$ at any vertex
is the Kesten--McKay measure $\varrho_k(t)\,\mathrm dt$ \cite{Kesten59,McKay81}, where
\[
\varrho_k(t)=\frac{k\sqrt{4(k-1)-t^2}}{2\pi(k^2-t^2)}\qquad(\abs t<\sk).
\]
In particular $A$ has purely absolutely continuous spectrum. Its Green
function is geometric in the distance \cite{Woess00}. At the energy
$-k$ the formula takes the following form.

\begin{lemma}[The Green function at the incidence energy]\label{lem:resolvent-minus-k}
For $k\ge3$,
\[
(k+A)^{-1}(x,y)=\frac{q}{k(q-1)}\Bigl(-\frac1q\Bigr)^{d(x,y)}.
\]
\end{lemma}

\begin{proof}
Fix $y$ and seek a radial solution $G(x)=\gamma_k r^{d(x,y)}$.
At distance $n\ge1$, one neighbor is at distance $n-1$ and the other
$q$ neighbors are at distance $n+1$. Hence
\[
 ((k+A)G)(x)=\gamma_k r^{n-1}(1+kr+qr^2).
\]
The choice $r=-1/q$ makes this zero. At the center, the equation
$(k+A)G(y)=1$ becomes
\[
 \gamma_k k(1+r)=1,\qquad \gamma_k=\frac{q}{k(q-1)}.
\]
Finally,
\[
 \sum_x|G(x)|^2
 =\gamma_k^2\left(1+\sum_{n\ge1}kq^{n-1}q^{-2n}\right)<\infty.
\]
Thus $G$ is an $\ell^2$ solution of $(k+A)G=\delta_y$.
Invertibility from \cref{lem:NN} identifies it with
$(k+A)^{-1}\delta_y$.
\end{proof}

This Green function gives an explicit formula for the projection onto
$\Ker N$.

\begin{proposition}[The incidence projection]\label{prop:projection}
For $k\ge3$ the orthogonal projection of $\ell^2(E_0)$ onto $\Ker N$ is
\[
P=I-N^*(k+A)^{-1}N,\qquad\text{with kernel}\qquad P(e,e')=\Ck\Bigl(-\frac1q\Bigr)^{d_L(e,e')},\qquad
\Ck=\frac{k-2}{k}.
\]
\end{proposition}

\begin{proof}
Since $NN^*=k+A$, direct multiplication gives
\[
\begin{aligned}
 P^2
 &=I-2N^*(k+A)^{-1}N
       +N^*(k+A)^{-1}(NN^*)(k+A)^{-1}N=P,\\
 NP&=N-(NN^*)(k+A)^{-1}N=0.
\end{aligned}
\]
The operator is self-adjoint and fixes every $c\in\Ker N$.
Consequently it is the orthogonal projection onto $\Ker N$.

Use $\gamma_k=q/[k(q-1)]$ and $r=-1/q$ from
\cref{lem:resolvent-minus-k}. Then
\[
 (N^*(k+A)^{-1}N)(e,e')
 =\gamma_k\sum_{x\in e,\,y\in e'}r^{d(x,y)}.
\]
Write $e=\{x_0,x_1\}$. If $e=e'$, the ordered endpoint pairs
$(x_0,x_0)$, $(x_1,x_1)$, $(x_0,x_1)$ and $(x_1,x_0)$ have distances
$0,0,1,1$, respectively.
Thus
\[
 (N^*(k+A)^{-1}N)(e,e)=2\gamma_k(1+r)=\frac2k,
 \qquad P(e,e)=1-\frac2k=\Ck.
\]
If $d_L(e,e')=j\ge1$, label the unique minimal tree path containing the two
edges as $x_0,x_1,\ldots,x_j,x_{j+1}$, with
$e=\{x_0,x_1\}$ and $e'=\{x_j,x_{j+1}\}$.
The nearer endpoints $x_1$ and $x_j$ are joined by $j-1$ base edges,
and the four endpoint distances are
\[
\begin{aligned}
 d(x_1,x_j)&=j-1,& d(x_0,x_j)&=j,\\
 d(x_1,x_{j+1})&=j,& d(x_0,x_{j+1})&=j+1.
\end{aligned}
\]
For $j=1$, the nearer endpoints coincide, so these distances are
$0,1,1,2$. These are base-tree distances, whereas $j$ is the
line-graph distance. Consequently,
\[
 \sum_{x\in e,\,y\in e'}r^{d(x,y)}
 =r^{j-1}+2r^j+r^{j+1}=r^{j-1}(1+r)^2.
\]
Therefore
\[
\begin{aligned}
 (N^*(k+A)^{-1}N)(e,e')
 &=\gamma_k r^{j-1}(1+r)^2=-\frac{q-1}{k}r^j,\\
 P(e,e')&=\frac{q-1}{k}r^j=\Ck\left(-\frac1q\right)^j.
\end{aligned}
\]
\end{proof}

\begin{figure}[htbp]
\centering
\includegraphics[width=315.70050pt,height=184.58582pt]{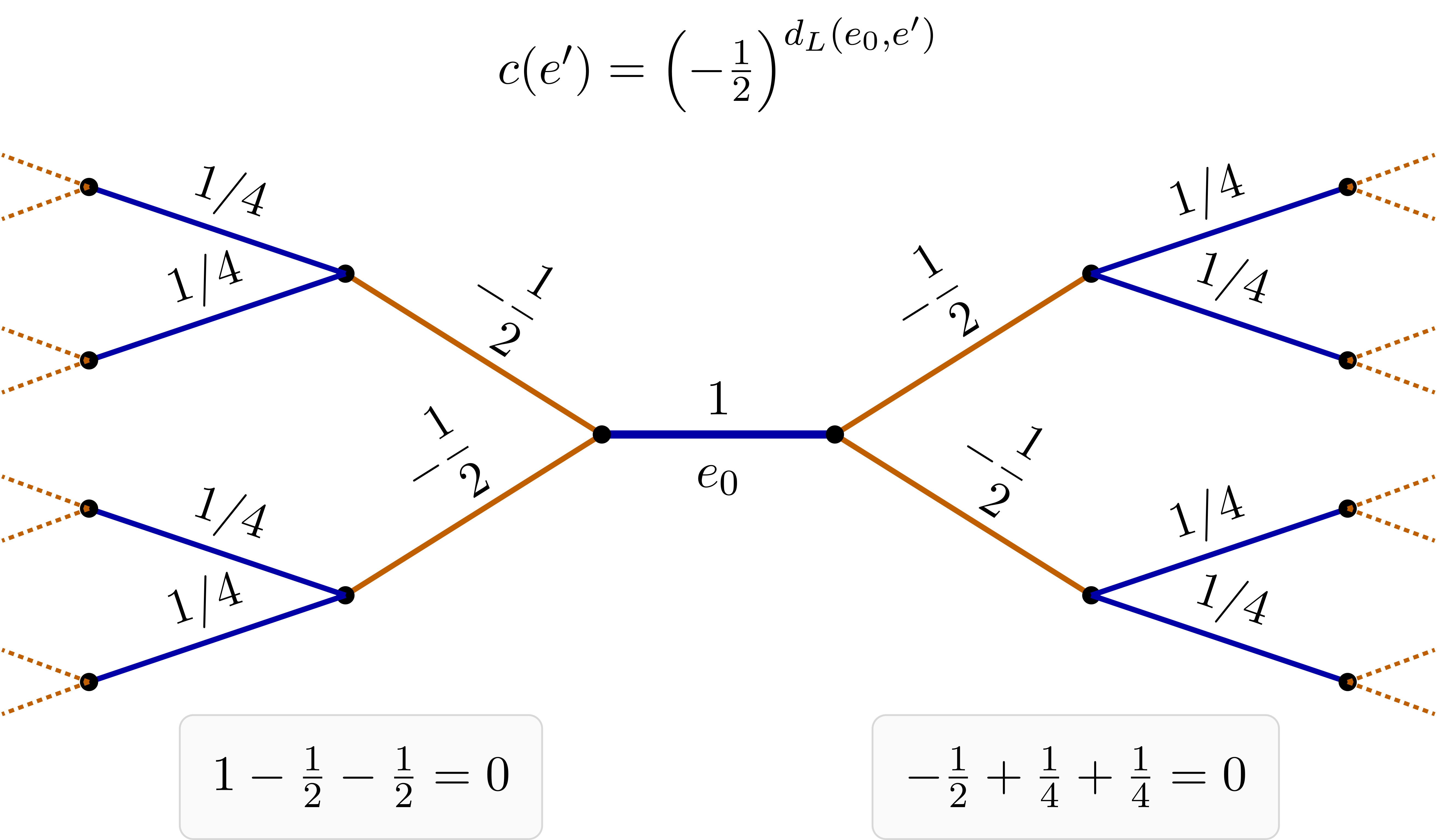}
\caption{Signed coefficients of $c=P\delta_{e_0}/C_3$ on the cubic tree.
The central coefficient is one and each vertex sum vanishes.
The pattern continues along the dotted branches. Multiplying each
coefficient by $\psi_i$ gives a cell-energy eigenvector.}
\label{fig:incidence-cancellation}
\end{figure}

The projection formula also describes the cancellation at each vertex.
As Figure~\ref{fig:incidence-cancellation} shows, branching allows an
edge coefficient to split into smaller coefficients of the opposite
sign while preserving the incidence equation.

The diagonal $P(e,e)=(k-2)/k$ is the von Neumann dimension per edge
of the square-summable cycle space, after a bipartite gauge changes
$N$ to the oriented incidence operator. For a finite $k$-regular
quotient $G=(\mathcal V,\mathcal E)$, write $n_G=|\mathcal V|$ and
$e_G=|\mathcal E|$. The trace of $P$ over a fundamental edge set is
$e_G(k-2)/k=e_G-n_G$, the first $\ell^2$-Betti number of the universal
cover with its deck-group action \cite{Luck02}. Per base vertex this
is $(k-2)/2$, explaining the cell weight in \cref{prop:cell}.

A family $(f_j)_j$ in a Hilbert space $\mathcal K$ is a
\emph{tight frame} with bound $a>0$ if
$\sum_j|\langle f_j,h\rangle|^2=a\|h\|^2$ for every $h\in\mathcal K$.
It is a \emph{unit-norm tight frame} if every $f_j$ has norm one.
The term \emph{Parseval frame} refers to the case $a=1$ \cite{Christensen16}. In \cref{prop:kerN}, $f_j=P\delta_j$ and
$\mathcal K=\Ker N\subset\ell^2(E_0)$.

\begin{proposition}[Structure of $\Ker N$]\label{prop:kerN}
Let $k\ge3$.
\begin{enumerate}[(a)]
\item $\Ker N$ is infinite dimensional, hence of countably infinite Hilbert dimension.
\item $\Ker N$ contains no nonzero finitely supported vector.
\item $\{P\delta_e\}_{e\in E_0}$ is a Parseval frame of $\Ker N$, i.e.\
$\sum_e\abs{\ip{P\delta_e}c}^2=\norm c^2$ for all $c\in\Ker N$.  The frame is not orthogonal.
\item The vectors $\xi_e=P\delta_e/\sqrt{\Ck}$ are unit vectors with
$\abs{\xi_e(e')}=\sqrt{\Ck}\,q^{-d_L(e,e')}$, and
\[
\sum_{e':\,d_L(e,e')>n}\abs{\xi_e(e')}^2=\frac2k\,q^{-n}\qquad(n=0,1,2,\dots).
\]
The family $\{\xi_e\}$ is a tight frame with frame bound $k/(k-2)$.
\item $\Ker N=\Ker(A_L+2)$ is the eigenspace of the line graph $L(\Tk)$ at its bottom eigenvalue $-2$ \cite{HS04,Shirai00}.
\end{enumerate}
For $k=2$, $\Ker N=\{0\}$.
\end{proposition}

\begin{proof}
For (a), recall that a finite-rank orthogonal projection has trace
equal to its rank. Here
\[
 \sum_{e\in E_0}\ip{\delta_e}{P\delta_e}
 =\sum_{e\in E_0}\Ck=\infty.
\]
Thus $\Ker N$ is infinite dimensional. It is separable because $E_0$
is countable.

To prove (b), observe that the support of a nonzero finitely supported
edge function is a finite
forest. Choose a leaf $x$ of a component containing an edge, and let $e$
be its unique incident support edge. Then
\[
 (Nc)(x)=c_e\ne0.
\]
Such a function cannot belong to $\Ker N$.

For (c), take $c\in\Ker N$. Then $Pc=c$, and therefore
\[
 \sum_e|\ip{P\delta_e}c|^2
 =\sum_e|\ip{\delta_e}{Pc}|^2=\norm c^2.
\]
The frame is not orthogonal, since
$\ip{P\delta_e}{P\delta_{e'}}=P(e,e')\ne0$ for distinct edges.

For (d), there are $2q^n$ edges at line-graph distance $n\ge1$ from a fixed edge.
Using the projection kernel,
\[
\begin{aligned}
 \norm{\xi_e}^2
 &=\Ck\left(1+2\sum_{n\ge1}q^{-n}\right)
   =\Ck\frac{q+1}{q-1}=1,\\
 \sum_{d_L(e,e')>n}|\xi_e(e')|^2
 &=2\Ck\sum_{j>n}q^{-j}
   =\frac{2\Ck}{q-1}q^{-n}=\frac2kq^{-n}.
\end{aligned}
\]
Dividing the Parseval vectors by $\sqrt{\Ck}$ changes the frame bound
to $\Ck^{-1}=k/(k-2)$.

Finally, (e) follows from the edge-space incidence identity
\[
 A_L+2=N^*N\ge0,\qquad
 \Ker(A_L+2)=\Ker N.
\]
Thus $-2$ is the bottom eigenvalue of $A_L$.
For $k=2$, the equation on the line is $c_{n+1}=-c_n$.
Its only square-summable solution is zero.
\end{proof}

\begin{remark}[The cubic-tree comparison]\label{rem:ST}
For $k=3$, the normalized vectors are
$\xi_e(e')=3^{-1/2}(-1/2)^{d_L(e,e')}$. They agree with the
functions $F_z$ in \cite[Lemma~4.1]{ST12}, with $z$ identified with
the edge $e$. Their line-graph Laplacian is $-\Delta=4I-A_L$, so
their eigenspace for the eigenvalue $6$ is our $\Ker(A_L+2I)$. Their orthogonal
projection kernel is $\frac13(-1/2)^{d_L(e,e')}$
\cite[Theorem~4.5]{ST12}, and their unit-norm tight frame has bound
$3$ \cite[Theorem~4.6]{ST12}. Thus the Parseval vectors are
$P\delta_e=\xi_e/\sqrt3$. The formulas here extend this computation
to every $k\ge3$ and then to each Jacobi-cell eigenspace.
The unsigned incidence identities underlying the line-graph
description are also used in \cite[Section~4 and Appendix~A]{KFSH20}.
\end{remark}

\begin{lemma}[Incidence phases and gauge]\label{rem:gauge}
Let $G_0=(V_0,E_0)$ be a connected graph of bounded degree, and let
$N$ be its unsigned incidence operator. For phases $\zeta(x,e)$ of
modulus one at the incidence pairs $x\in e$, put
\[
 (N_\zeta c)(x)=\sum_{e\ni x}\zeta(x,e)c_e.
\]
Let $P$ and $P_\zeta$ be the orthogonal projections onto
$\Ker N$ and $\Ker N_\zeta$, respectively.
\begin{enumerate}[(a)]
\item If $G_0$ is a tree, there are vertex phases $\vartheta_x$ and edge
phases $\varpi_e$ such that $\zeta(x,e)=\vartheta_x\varpi_e$.
The diagonal unitaries $U_V=\diag(\vartheta_x)$ and
$U_E=\diag(\varpi_e)$ satisfy
\[
 N_\zeta=U_VNU_E,\qquad
 \Ker N_\zeta=U_E^*\Ker N,\qquad
 P_\zeta=U_E^*PU_E.
\]
\item On a connected graph, such a phase factorization exists if and
only if
\[
 \prod_{j=1}^r
 \frac{\zeta(x_j,e_j)}{\zeta(x_{j-1},e_j)}=1
\]
around every cycle $x_0,e_1,x_1,\ldots,e_r,x_r=x_0$.
Whenever it exists, the operator, kernel and projection identities
in part~(a) hold.
\end{enumerate}
\end{lemma}
\begin{proof}
Choose a root $o$ and set $\vartheta_o=1$. On a tree, proceed along each
edge $e=\{x,y\}$ from a vertex whose phase has been assigned to a new
vertex, and set
\[
 \varpi_e=\zeta(x,e)/\vartheta_x,\qquad
 \vartheta_y=\vartheta_x\zeta(y,e)/\zeta(x,e).
\]
Unique paths make this assignment consistent. Substitution in the
incidence equation gives $N_\zeta=U_VNU_E$. Since $U_V$ and $U_E$
are unitary, the kernel and projection identities follow.

For a general connected graph, a phase factorization makes the
cycle product telescope to one. Conversely, choose a spanning tree
and assign the vertex phases along it by the same recursion. For an
edge outside the spanning tree, its fundamental cycle has product
one precisely when
$\zeta(y,e)/\zeta(x,e)=\vartheta_y/\vartheta_x$.
Thus $\varpi_e=\zeta(x,e)/\vartheta_x$ gives the required factorization
on every edge. The same operator identities then follow.

The diagonal phases preserve supports and the absolute values of
projection entries, including diagonal masses. For the bipartite
orientation and sign $\eps_i$ at the $V_-$ endpoints, one may take
$U_E=I$, with $\vartheta_x=1$ on $V_+$ and $\vartheta_x=\eps_i$ on $V_-$.
The kernels then coincide exactly. For the usual oriented incidence
signs, the cycle product is $(-1)^r$, which explains the obstruction
from an odd cycle in \cref{ex:other-bases}.
\end{proof}

\Needspace{3.5\baselineskip}
\subsection{From incidence vectors to eigenvectors}

For the bipartite orientation, multiplication by the endpoint parity
on one part of the bipartition changes the incidence equation without
changing its kernel. We may therefore insert each normalized cell
mode into the projection and frame just constructed.

\begin{corollary}[The tree]\label{cor:tree-persistence}
Let $G_0=\Tk$ with the bipartite orientation, and let $B$ be any self-adjoint operator on $\ell^2(V_0)$.
Then $N_i=\Theta_iN$ with $\Theta_i=\diag(1\text{ on }V_+,\ \eps_i\text{ on }V_-)$, so that
\[
\Ker(J_B-\mu_i)=U_i\Ker N\qquad\text{for all }i.
\]
For $k\ge3$, this eigenspace is infinite dimensional, contains no nonzero finitely supported vector, and
its orthogonal projection is
\[
\Pi_i=U_iPU_i^*,\qquad \Pi_i\bigl((e,a),(e',a')\bigr)=\Ck\,\psi_i(a)\psi_i(a')\Bigl(-\frac1q\Bigr)^{d_L(e,e')},
\]
with all other matrix entries equal to zero.  For $k=2$, no $\mu_i$ is an eigenvalue of $J_B$.
\end{corollary}

\begin{proof}
The bipartite orientation gives
\[
 N_i=\Theta_iN,\qquad \Theta_i^*\Theta_i=I,
 \qquad\Ker N_i=\Ker N.
\]
Apply \cref{thm:persistence}. Since $U_i^*U_i=I$, the orthogonal
projection onto $U_i\Ker N$ is
\[
 \Pi_i=U_iPU_i^*.
\]
Its kernel follows by inserting the formula for $P$.
The dimension, finite-support, and $k=2$ assertions are exactly those
of \cref{prop:kerN}.
\end{proof}

This proves part~\textup{(b)} of \cref{main:protected}.
In particular, for $V=\beta+W\omega$ with arbitrary real random
variables $\omega_x$, the identity
$\Ker(J_V-\mu_i)=U_i\Ker N$ holds for every realization.

\begin{example}[Isolation on the regular tree]\label{ex:geometry}
On $\Tk$ with $k\ge3$, Kesten's theorem \cite{Kesten59} gives
$\lambda_i=k-\sk>0$. Every $\mu_i$ is an eigenvalue of infinite
multiplicity by \cref{cor:tree-persistence}. By \cref{thm:geometric}
all cell energies are isolated for bounded $B$, and all are accumulation
points for unbounded $B$.
\end{example}

\begin{proposition}[General trees and harmonic Dirichlet functions]\label{rem:HD}
Let $\mathcal T$ be an infinite connected bounded-degree tree. For every
self-adjoint $B$ on its base vertices,
\[
 \Ker(J_B-\mu_i)\cong\mathbf{HD}(\mathcal T)/\C,
\]
where $\mathbf{HD}(\mathcal T)$ denotes the harmonic functions of finite Dirichlet
energy. See \cite[Section~9.3]{LP16} and \cite{Soardi94}.
\end{proposition}
\begin{proof}
By the tree gauge of \cref{rem:gauge},
$\Ker N_i$ is unitarily equivalent to the square-summable divergence kernel,
where
\[
 (\partial c)(x)=\sum_{u_e=x}c_e-\sum_{w_e=x}c_e.
\]
Every edge function on a tree can be integrated along the unique paths from a
root. Thus $c=d\varphi$, with $\varphi$ unique up to a constant and
\[
 (d\varphi)(e)=\varphi(w_e)-\varphi(u_e).
\]
The two relevant conditions become
\[
 \partial d\varphi=0\quad\Longleftrightarrow\quad\varphi\text{ is harmonic},
 \qquad
 \norm{d\varphi}_{\ell^2(E_0)}^2<\infty
       \quad\Longleftrightarrow\quad\varphi\text{ has finite Dirichlet energy}.
\]
The identification now follows from \cref{thm:persistence}.
For $\Tk$, $k\ge3$, this space is infinite dimensional by \cref{prop:kerN}.
\end{proof}

\subsection{Spectral measures and the common reducing subspace}\label{sec:structure}

In this subsection $G_0=\Tk$ with $k\ge3$ and the bipartite orientation, $Q$ satisfies \cref{ass:Q}, and $B$ is
an arbitrary self-adjoint operator on $\ell^2(V_0)$. Define the vertex spectral
measure by
\[
 \ip{\delta_x}{F(J_B)\delta_x}
   =\int_{\R}F(E)\,\mathrm d\mathsf s_x^B(E)
 \qquad(F\text{ bounded Borel}).
\]
Since the bounded functional calculus acts on all of $\Hil$, the definition
also applies when $\delta_x\notin\Dom(J_B)$. Put
\[
\cF_i=U_i\Ker N=\Ran\Pi_i,\qquad \cF=\bigoplus_{i=1}^m\cF_i .
\]
The spaces $\cF_i$ are mutually orthogonal because the $\psi_i$ are.

\begin{proposition}[Eigenprojections and local atoms]\label{prop:eigenprojection}
Let $B$ be self-adjoint.
\begin{enumerate}[(a)]
\item $E_{J_B}(\{\mu_i\})=\Pi_i$, where $E_{J_B}$ is the spectral measure of $J_B$ and $\Pi_i$ is the
projection of \cref{cor:tree-persistence}.
\item $\mathsf s^B_{(e,a)}(\{\mu_i\})=\Ck\,\psi_i(a)^2$ and $\mathsf s^B_x(\{\mu_i\})=0$ for $x\in V_0$.  In particular
the atom also vanishes at inserted vertices where $\psi_i(a)=0$, even though $\cF_i\neq0$.
\item The vectors $U_i\xi_e$, with $\xi_e$ as in \cref{prop:kerN}(d), are normalized eigenvectors of $J_B$
at $\mu_i$.  They vanish on $V_0$, form a tight frame of $\cF_i$ with bound $k/(k-2)$, and satisfy
\[
\sum_{e':\,d_L(e,e')>n}\ \sum_{a=1}^m\abs{(U_i\xi_e)(e',a)}^2=\frac2k\,q^{-n}\qquad(n=0,1,2,\dots).
\]
\end{enumerate}
\end{proposition}

\begin{proof}
For a self-adjoint operator, the spectral projection of a singleton
projects onto its eigenspace. Thus
\[
 E_{J_B}(\{\mu_i\})=\Pi_i,
 \qquad \mathsf s_x^B(\{\mu_i\})=\ip{\delta_x}{\Pi_i\delta_x}.
\]
The projection kernel gives the point masses in (b).
For (c), the isometry $U_i$ preserves norms and frame bounds, and
\[
 \sum_{a=1}^m|(U_i\xi_e)(e',a)|^2
 =|\xi_e(e')|^2\sum_{a=1}^m|\psi_i(a)|^2
 =|\xi_e(e')|^2.
\]
Summing over the indicated edges gives the claimed tail.
\end{proof}

The decomposition has four consequences for the spectral type and
for the dynamics.

The \emph{maximal spectral type} of a self-adjoint operator $H$ is
the measure class of a positive measure $\nu$ for which
$\nu(\Omega)=0$ exactly when $E_H(\Omega)=0$, for every Borel set
$\Omega\subset\R$. Here the base vectors suffice to detect these null
sets on $\cF^\perp$.

\begin{corollary}[Consequences]\label{cor:consequences}
Let $G_0=\Tk$ with $k\ge3$ and the bipartite orientation.
Let $(x_n)_{n\ge1}$ enumerate $V_0$ and put $\mathsf s_B=\sum_n2^{-n}\mathsf s^B_{x_n}$.
\begin{enumerate}[(a)]
\item The maximal spectral type of $J_B^\perp$ is that of $\mathsf s_B$.  In particular, if $\mathsf s^B_x$ is
absolutely continuous on a Borel set $\Omega$ for every $x\in V_0$, then $J_B^\perp$ has purely absolutely
continuous spectrum in $\Omega$. If some $\mathsf s^B_x$ has a nonzero absolutely continuous component on $\Omega$,
then so does $J_B^\perp$.
\item $\spec(J_B)=\{\mu_1,\dots,\mu_m\}\cup\spec(J_B^\perp)$, and no $\mu_i$ is an eigenvalue of
$J_B^\perp$.  The point $\mu_i$ may still lie in $\spec(J_B^\perp)$ as a limit of other spectrum.
\item $e^{-itJ_B}\Pi_i=e^{-it\mu_i}\Pi_i$ for all $t$.  Thus the vertex probabilities of each
\emph{single-band} component are independent of time and of $B$.  For a superposition of components from
different flat bands, the evolution is still independent of $B$, but interference can make individual
vertex probabilities time-dependent. The total probability on each inserted cell remains
time-independent.
\item For every inserted vertex $(e,a)$,
\[
\lim_{T\to\infty}\frac1T\int_0^T\abs{\ip{\delta_{(e,a)}}{e^{-itJ_B}\delta_{(e,a)}}}^2\dd t\ \ge\
\Ck^2\sum_{i=1}^m\psi_i(a)^4,
\]
uniformly in $B$.
\end{enumerate}
\end{corollary}

\begin{proof}
For (a), consider a Borel set $\Omega$. We have
\[
 \mathsf s_B(\Omega)=0
 \quad\Longleftrightarrow\quad
 \mathsf s_{x_n}^B(\Omega)=0\ \text{for every }n
 \quad\Longleftrightarrow\quad
 E_{J_B}(\Omega)\delta_{x_n}=0\ \text{for every }n.
\]
Spectral projections commute with bounded Borel functions of $J_B$.
The last condition therefore makes $E_{J_B}(\Omega)$ vanish on the closed
reducing span $\cC_B=\cF^\perp$. The converse is immediate.
This proves the maximal spectral-type assertion.
The absolute-continuity conclusions follow by restriction to $\Omega$.

For (b), the reducing decomposition gives
\[
 \spec(J_B)=\{\mu_1,\ldots,\mu_m\}\cup\spec(J_B^\perp),
 \qquad
 \Ker(J_B^\perp-\mu_i)=\Ker(J_B-\mu_i)\cap\cF^\perp=\{0\}.
\]

For (c), write $f=\sum_iU_ic^{(i)}$, where $c^{(i)}\in\Ker N$.
On the inserted cell $e$,
\[
 (e^{-itJ_B}f)_e=\sum_i e^{-it\mu_i}c^{(i)}(e)\psi_i.
\]
Orthonormality of the cell eigenvectors gives
\[
 \sum_{a=1}^m|(e^{-itJ_B}f)(e,a)|^2=\sum_i|c^{(i)}(e)|^2.
\]
For a single-band component, even each coordinate modulus is constant.
Cross terms between distinct $\mu_i$ may vary at an individual coordinate.

Assertion (d) is the atomic form of Wiener's theorem \cite{Katznelson04}.
Set $\mathsf s=\mathsf s^B_{(e,a)}$ and
\[
 \Phi_T(r)=\frac1T\int_0^T e^{-itr}\,\mathrm dt.
\]
Fubini's theorem gives
\[
 \frac1T\int_0^T\left|\int e^{-its}\,\mathrm d\mathsf s(s)\right|^2\mathrm dt
 =\iint \Phi_T(s-r)\,\mathrm d\mathsf s(s)\,\mathrm d\mathsf s(r).
\]
Since $|\Phi_T|\le1$ and $\Phi_T(s-r)\to\one_{\{s=r\}}$, dominated convergence yields
\[
 \lim_{T\to\infty}\frac1T\int_0^T
      \left|\int e^{-its}\,\mathrm d\mathsf s(s)\right|^2\mathrm dt
 =\sum_E\mathsf s(\{E\})^2
 \ge\Ck^2\sum_i\psi_i(a)^4.
\]
The last step retains the known atoms from \cref{prop:eigenprojection}.
\end{proof}

For example, fix an edge $e_0$ of $\Tk$, $k\ge3$, and take the unit
vector $\xi_{e_0}\in\Ker N$ from \cref{prop:kerN}(d).
For the two-site cell $Q=\begin{psmallmatrix}0&c_1\\c_1&0\end{psmallmatrix}$,
let $f=(U_1\xi_{e_0}+U_2\xi_{e_0})/\sqrt2$.
The cell eigenvectors $(1,1)^{\mathsf T}/\sqrt2$ and
$(1,-1)^{\mathsf T}/\sqrt2$ give
\[
 (e^{-itJ_B}f)_e=\xi_{e_0}(e)
 \begin{pmatrix}\cos(c_1t)\\-i\sin(c_1t)\end{pmatrix}.
\]
The probabilities at the two vertices oscillate, while their sum
on cell $e$ remains $|\xi_{e_0}(e)|^2$.

\subsubsection*{Cell measures}
To combine the local masses into a cell measure, assign weight $1$ to the base
vertex $x$ and weight $1/2$ to each inserted vertex in its $k$ incident cells.
The weighted count $p=1+km/2$ need not be an integer or the size of a fundamental
domain. Define the \emph{cell measure}
\[
\nu^B_x=\frac1p\Bigl(\mathsf s^B_x+\frac12\sum_{e\ni x}\sum_{a=1}^m\mathsf s^B_{(e,a)}\Bigr).
\]

\begin{proposition}[Cell weights]\label{prop:cell}
For every self-adjoint $B$, every $x\in V_0$, and every $i$,
\[
\nu^B_x(\{\mu_i\})=\frac{k-2}{km+2},\qquad \nu^B_x\bigl(\R\setminus\spec(Q)\bigr)=\frac{2(m+1)}{km+2}.
\]
No averaging over $x$ or over $B$ is involved.
\end{proposition}

\begin{proof}
The base contributes no point mass at $\mu_i$. Each incident cell
contributes $\Ck\sum_a\psi_i(a)^2=\Ck$. Hence
\[
 \nu_x^B(\{\mu_i\})
 =\frac{k\Ck}{2p}=\frac{k-2}{km+2}.
\]
There are $m$ cell energies and $\nu_x^B(\R)=1$. Therefore
\[
 \nu_x^B(\R\setminus\spec(Q))
 =1-\frac{m(k-2)}{km+2}=\frac{2(m+1)}{km+2}.
\qedhere
\]
\end{proof}

\begin{remark}[The periodic-tree index]\label{rem:aomoto}
For a constant base potential, the decorated tree is the universal cover
of the subdivision of a finite connected $k$-regular graph
$G=(\mathcal V,\mathcal E)$, so $2e_G=kn_G$.
Write $G^{(m)}$ for the subdivided quotient. For $B=vI$ the
density-of-states measure averages the local measures over a fundamental domain,
\[
 \nu_{\rm per}(\Omega)\eqdef
 \frac{1}{n_G+me_G}\sum_{x\in V(G^{(m)})}\mathsf s_{\widetilde x}^{vI}(\Omega),
\]
where $\Omega\subset\R$ is Borel and $\widetilde x$ is any lift of $x$.
Periodicity makes the choice of lift immaterial.

The Aomoto support $\mathcal S_i$ is the set of quotient vertices at which the
cell-energy eigenspace does not vanish. By
\cref{prop:eigenprojection}(b), it consists exactly of the inserted
coordinates where $\psi_i$ is nonzero.

The endpoints of $\psi_i$ are nonzero, and two consecutive zero
coordinates would force the whole vector to vanish by the Jacobi
recurrence. If there are $z_i$ zero coordinates, each subdivided edge
therefore contributes $z_i+1$ nonzero path components. The exterior vertex boundary
$\partial \mathcal S_i=\{x\notin \mathcal S_i:x\sim y\text{ for some }y\in \mathcal S_i\}$
consists of all base vertices and all inserted zeros.
Thus the support has $e_G(z_i+1)$ components and
$n_G+e_Gz_i$ boundary vertices.
Aomoto's index formula \cite{Aomoto91}, in the form of
\cite[Theorem~8.1]{ABS20} or
\cite[Theorem~3.1]{BGM22}, gives $\nu_{\rm per}(\{\mu_i\})$ as
\[
 \frac{e_G(z_i+1)-(n_G+e_Gz_i)}{n_G+me_G}
 =\frac{e_G-n_G}{n_G+me_G}
 =\frac{k-2}{km+2}.
\]
The zeros cancel from the count. This quotient-averaged atom agrees
with the local cell weight proved above for every self-adjoint $B$.
\end{remark}

\section{Spectral reduction and quantitative isolation}\label{sec:reduction-spectra}
In \cref{prop:inverse-gap} we bounded the isolation distance $d_i(B)$
at $\mu_i$ using the two extreme potentials $v_-$ and $v_+$.
We now locate the rest of the spectrum. Away from $\spec(Q)$ we can eliminate all inserted
coordinates at once. On a regular tree the resulting equation determines
the bands for a constant potential and gives an enclosure for every
self-adjoint $B$, even when its spectrum is disconnected or unbounded.

\subsection{Eliminating the cell coordinates}
Since the base operator may be unbounded, the elimination must retain its
domain. We begin with the Frobenius--Schur factorization
\cite{Tretter08}, under the assumption that the inserted block is invertible.

\begin{lemma}[Schur factorization]\label{lem:schur}
Let $B$ be self-adjoint on $\Hil_0$, let $X:\Hil_0\to\Hil_1$ and $\mathbf D=\mathbf D^*$ on $\Hil_1$ be
bounded, and let $H=\begin{psmallmatrix}B&X^*\\X&\mathbf D\end{psmallmatrix}$ on $\Dom(B)\oplus\Hil_1$.
Let $z\in\C$ be such that $\mathbf D-z$ is boundedly invertible, and put
$S_B(z)=B-z-X^*(\mathbf D-z)^{-1}X$ on $\Dom(B)$.  Then $z\in\rho(H)$ if and only if
$S_B(z):\Dom(B)\to\Hil_0$ is a bijection, and in that case
$\iota_0^*(H-z)^{-1}\iota_0=S_B(z)^{-1}$, where $\iota_0:\Hil_0\to\Hil$, $f\mapsto(f,0)$, is the
isometric inclusion.  The same holds when $B$ is replaced by a bounded non-self-adjoint operator.
\end{lemma}

\begin{proof}
Put $R_D=(\mathbf D-z)^{-1}$. The required factorization is
\[
 H-z=
 \begin{pmatrix}I&X^*R_D\\0&I\end{pmatrix}
 \begin{pmatrix}S_B(z)&0\\0&\mathbf D-z\end{pmatrix}
 \begin{pmatrix}I&0\\R_DX&I\end{pmatrix}.
\]
The right factor preserves $\Dom(B)\oplus\Hil_1$ because it changes only
the second coordinate. Its inverse changes $R_DX$ to $-R_DX$.
The left factor is a bounded bijection of $\Hil$.

Thus $H-z$ is bijective exactly when $S_B(z)$ is bijective.
Both operators are closed, so the closed graph theorem makes their
inverses bounded whenever they exist.

We can therefore invert the factors to obtain
\[
 (H-z)^{-1}=
 \begin{pmatrix}
 S_B^{-1}&-S_B^{-1}X^*R_D\\
 -R_DXS_B^{-1}&R_D+R_DXS_B^{-1}X^*R_D
 \end{pmatrix}.
\]
The upper-left block is the asserted compression. The same calculation
applies to bounded non-self-adjoint $B$, since the factorization
requires only the stated domain and invertibility assumptions.
\end{proof}

\subsection{The cell resolvent and its polynomials}\label{sec:chain-functions}
Because the inserted cells are identical, the reduction is determined by
two entries of the cell resolvent. Throughout this subsection the base
graph is $k$-regular. For $z\notin\spec(Q)$, these entries are
\[
\begin{aligned}
 g(z)&=\ip{\mathbf e_1}{(Q-z)^{-1}\mathbf e_1}
          =\sum_j\frac{w_j}{\mu_j-z},\\
 h(z)&=\ip{\mathbf e_1}{(Q-z)^{-1}\mathbf e_m}
          =\sum_j\frac{\eps_jw_j}{\mu_j-z}.
\end{aligned}
\]
By reflection symmetry, $\ip{\mathbf e_m}{(Q-z)^{-1}\mathbf e_m}=g(z)$.  Define
\begin{equation}\label{eq:defs}
\begin{gathered}
\ell=-\frac{1}{\alpha^2h},\\
R=-\frac{z+k\alpha^2g}{\alpha^2h},\qquad R_v=R-v\ell=\frac{v-z-k\alpha^2g}{\alpha^2h}\quad(v\in\C).
\end{gathered}
\end{equation}
For constant $v$, these are the spectral-decimation functions of the
substituted cell, in the normalization of \cite{MT03,MBOT23}.
Recursive spectral relations on self-similar graphs appear in the
early work of Rammal and Toulouse \cite{RT82}. Fukushima and Shima
\cite{FS92} developed the rigorous spectral analysis of the
Sierpi\'nski gasket.

\begin{lemma}[Cell polynomials and endpoint identities]\label{lem:R}
The functions in \eqref{eq:defs} have the following properties.
\begin{enumerate}[(a)]
\item $h(z)=(-1)^{m+1}c_Q/\det(Q-z)$.  Consequently
\[
\ell(z)=\frac{1}{\alpha^2c_Q}\prod_{j=1}^m(z-\mu_j)
\]
is a real polynomial of degree $m$ whose zeros are exactly the $\mu_i$, all simple, and
$\ell'(\mu_i)=\eps_i/(\alpha^2\psi_i(1)^2)$.
\item For every $v$, $R_v$ is a polynomial of degree $m+1$ with leading coefficient $1/(\alpha^2c_Q)$.
\item $R_v(\mu_i)=-k\eps_i$ for every $v$ and every $i$.
\item With $g_i^+,h_i^+$ as in \cref{lem:chain} and
\begin{equation}\label{eq:kappa}
\kappa_i\eqdef \mu_i+k\alpha^2\bigl(g_i^+-\eps_ih_i^+\bigr),
\end{equation}
we have, for every $v$,
\[
R_v'(\mu_i)=\frac{\eps_i\,(\kappa_i-v)}{\alpha^2\psi_i(1)^2}.
\]
\item (Monotonicity identity.)  For $z\notin\spec(Q)$ and $v\in\C$,
\[
\ell(z)^{-1}R_v'(z)=1+\alpha^2\sum_j\frac{\psi_j(1)^2\bigl(k+\eps_jR_v(z)\bigr)}{(\mu_j-z)^2}.
\]
In particular, for real $E\notin\spec(Q)$ and real $v$, $\ell(E)^{-1}R_v'(E)\ge1$ whenever
$\abs{R_v(E)}\le k$.
\end{enumerate}
\end{lemma}

\begin{proof}
\proofstep{(a) The endpoint cofactor}
Deleting row $m$ and column $1$ from $Q-z$ leaves a lower triangular
matrix with diagonal $c_1,\ldots,c_{m-1}$. Cramer's rule therefore gives
\[
 h(z)=\frac{(-1)^{m+1}c_Q}{\det(Q-z)},\qquad
 \det(Q-z)=(-1)^m\prod_{j=1}^m(z-\mu_j).
\]
Substituting in $\ell=-1/(\alpha^2h)$ proves the polynomial formula.
At a fixed cell energy, the spectral resolution gives
\[
 h(z)=-\frac{\eps_iw_i}{z-\mu_i}+O(1),\qquad
 \ell(z)=\frac{\eps_i}{\alpha^2w_i}(z-\mu_i)
             +O((z-\mu_i)^2).
\]

\proofstep{(b) Polynomial cancellation}
Let $Q^\flat$ be $Q$ with its first row and column deleted. Then
\[
 g(z)=\frac{\det(Q^\flat-z)}{\det(Q-z)},\qquad
 R_v(z)=(z-v)\ell(z)+k\alpha^2g(z)\ell(z).
\]
The product $g\ell$ has degree $m-1$, whereas $(z-v)\ell$ has degree
$m+1$. Thus the first term determines the degree and leading
coefficient of $R_v$.

\proofstep{(c)--(d) The value and derivative at a cell energy}
Set $u=z-\mu_i$. The regular parts of the two corners are
\[
 g(z)=-\frac{w_i}{u}+g_i^++O(u),\qquad
 h(z)=-\frac{\eps_iw_i}{u}+h_i^++O(u).
\]
After multiplying numerator and denominator of $R_v$ by $-u$,
\[
 R_v(\mu_i+u)=
 \frac{-k\alpha^2w_i+
       (\mu_i-v+k\alpha^2g_i^+)u+O(u^2)}
      {\alpha^2\eps_iw_i-\alpha^2h_i^+u+O(u^2)}.
\]
The constant term is $-k\eps_i$. The coefficient of $u$ is
\[
\begin{aligned}
 R_v'(\mu_i)
 &=\frac{\eps_i(\mu_i-v+k\alpha^2g_i^+)}{\alpha^2w_i}
     -\frac{k h_i^+}{w_i}\\
 &=\frac{\eps_i}{\alpha^2w_i}
       \bigl[\mu_i-v+k\alpha^2(g_i^+-\eps_i h_i^+)\bigr]
 =\frac{\eps_i(\kappa_i-v)}{\alpha^2w_i}.
\end{aligned}
\]

\proofstep{(e) The monotonicity identity}
Differentiating $\ell^{-1}R_v=z-v+k\alpha^2g$ gives
\[
\begin{aligned}
 \ell^{-1}R_v'
 &=1+k\alpha^2g'-(\ell^{-1})'R_v\\
 &=1+\alpha^2\sum_j
       \frac{w_j(k+\eps_jR_v)}{(\mu_j-z)^2}.
\end{aligned}
\]
For real $E,v$ with $|R_v(E)|\le k$, every numerator
$k+\eps_jR_v(E)$ is nonnegative. The lower bound follows.
\end{proof}

On the line ($k=2$), \eqref{eq:kappa} and the pseudoinverse entries
of \cref{lem:chain} identify $\kappa_i$ as both the shear constant at
$\mu_i$ and the constant potential at which the periodic gap at
$\mu_i$ closes. The companion manuscript \cite{JacobiChains}
discusses these two roles of $\kappa_i$.

\begin{example}[One-site and two-site cells]\label{ex:m12}
The one-site cell $Q=[0]$ with $\alpha=1$ on $\mathbb T_3$ will be
our running example.
\emph{One inserted vertex.} For $Q=[b]$, the cell data and corner functions are
\[
 \mu_1=b,\qquad\psi_1=1,\qquad\eps_1=1,\qquad
 g(z)=h(z)=\frac1{b-z}.
\]
Consequently
\[
 \ell(z)=\frac{z-b}{\alpha^2},\qquad
 R_v(z)=\frac{(z-v)(z-b)}{\alpha^2}-k,
 \qquad \kappa_1=b.
\]
In particular, $R_v'(b)=(b-v)/\alpha^2$.

\emph{Two inserted vertices.} For
\[
 Q=\begin{pmatrix}b&c\\c&b\end{pmatrix},\qquad c=c_1>0,
\]
the two modes are
\[
\begin{array}{@{}ccc@{}}
\toprule
\text{energy}&\text{normalized eigenvector}&\text{parity}\\
\midrule
\mu_1=b+c&2^{-1/2}(1,1)&\eps_1=1\\
\mu_2=b-c&2^{-1/2}(1,-1)&\eps_2=-1\\
\bottomrule
\end{array}
\]
and the pseudoinverse corners satisfy
\[
 g_1^+=-h_1^+=-\frac1{4c},\qquad
 g_2^+=h_2^+=\frac1{4c}.
\]
Substitution gives
\[
 \kappa_1=b+c-\frac{k\alpha^2}{2c},\qquad
 \kappa_2=b-c+\frac{k\alpha^2}{2c},\qquad
 \ell(z)=\frac{(z-b)^2-c^2}{\alpha^2c}.
\]
\end{example}

\subsection{The reduced spectral problem}\label{sec:schur}
We now apply these cell identities to the decorated operator.
The next two results hold on every infinite regular base graph.
In \cref{prop:schur,cor:criterion}, $G_0$ is any countably infinite
$k$-regular simple graph with $k\ge2$, with any orientation,
and $B$ is self-adjoint on $\ell^2(V_0)$. Reflection symmetry of $Q$
is the only symmetry used. The degree $k$ in $R$ is that of this graph.

\begin{proposition}[Schur reduction]\label{prop:schur}
For $z\notin\spec(Q)$, $X^*({D}-z)^{-1}X=k\alpha^2g(z)+\alpha^2h(z)A$.  Consequently, for every
self-adjoint $B$,
\[
S_B(z)\eqdef B-z-X^*({D}-z)^{-1}X=\ell(z)^{-1}\bigl[A+\ell(z)B-R(z)\bigr]\qquad\text{on }\Dom(B),
\]
and for $z\in\rho(J_B)\setminus\spec(Q)$,
\[
\iota_0^*(J_B-z)^{-1}\iota_0=\ell(z)\bigl(A+\ell(z)B-R(z)\bigr)^{-1}.
\]
The same identities hold for bounded non-self-adjoint $B$.
\end{proposition}

\begin{proof}

Both diagonal corners of $(Q-z)^{-1}$ equal $g(z)$ and both opposite
corners equal $h(z)$. At either endpoint $x$ of an oriented edge
$e=\{x,y\}$, the contribution is
$\alpha^2[g(z)f(x)+h(z)f(y)]$. Summing the $k$ terms gives
\[
 (X^*(D-z)^{-1}Xf)(x)
 =k\alpha^2g(z)f(x)+\alpha^2h(z)(Af)(x).
\]
This calculation does not require a bipartite graph or the tree property.

Substituting $\ell^{-1}=-\alpha^2h$ and
$\ell^{-1}R=z+k\alpha^2g$ gives
\[
\begin{aligned}
 S_B(z)
 &=B-z-k\alpha^2g(z)I-\alpha^2h(z)A\\
 &=\ell(z)^{-1}\bigl[A+\ell(z)B-R(z)\bigr].
\end{aligned}
\]
This is an equality on $\Dom(B)$. The base-resolvent identity follows
from \cref{lem:schur} by inversion.
\end{proof}

With $V=\beta+W\omega$, the bracket for $B=M_V$ becomes
\begin{equation}\label{eq:effective}
A+\ell(z)M_V-R(z)=A+W\ell(z)M_\omega-R_\beta(z).
\end{equation}
At real $E\notin\spec(Q)$, \eqref{eq:effective} gives an Anderson operator on $G_0$ at energy $t=R_\beta(E)$
with coupling $W\ell(E)$. On regular trees, the random spectral type
of such operators is studied in \cite{AW13,Klein98}. If $W\ne0$,
the coupling is a polynomial in $E$ whose zeros are exactly the cell
energies (\cref{lem:R}(a)).

Although $R$ and $\ell$ extend polynomially through each $\mu_i$,
the block $Q-\mu_i$ is singular. The following Schur criterion
therefore applies only off $\spec(Q)$.
On an infinite connected base, the eigenspaces at the $\mu_i$ are
determined by compatibility, as in \cref{thm:persistence}.

\begin{corollary}[Spectral criterion]\label{cor:criterion}
Let $E\in\R\setminus\spec(Q)$.  Then
\[
E\in\spec(J_B)\iff R(E)\in\spec\bigl(A+\ell(E)B\bigr).
\]
For $B=M_V$ with $V=\beta+W\omega$, this is equivalent to $R_\beta(E)\in\spec(A+W\ell(E)M_\omega)$.
\end{corollary}

\begin{proof}
At real $E\notin\spec(Q)$, the number $\ell(E)$ is real and nonzero. Thus $A+\ell(E)B$ is self-adjoint on $\Dom(B)$,
and \cref{lem:schur,prop:schur} give
\[
\begin{aligned}
 E\notin\spec(J_B)
 &\quad\Longleftrightarrow\quad
       S_B(E):\Dom(B)\to\Hil_0\ \text{is bijective}\\
 &\quad\Longleftrightarrow\quad
       R(E)\notin\spec\bigl(A+\ell(E)B\bigr).
\end{aligned}
\]
For $B=M_{\beta+W\omega}$, separating the scalar term $\beta\ell(E)$
gives the stated equivalent form.
\end{proof}

\begin{corollary}[Constant-potential spectrum]\label{cor:clean}
Let $G_0=\Tk$ with $k\ge3$. For every $v\in\R$,
\[
\spec(J_v)=\spec(Q)\cup\{E\in\R:\abs{R_v(E)}\le\sk\}.
\]
The second set consists of $m+1$ pairwise disjoint compact intervals
(the bands). None contains a cell energy $\mu_i$. The spectrum of
$J_v^\perp$ is purely absolutely continuous.
\end{corollary}

\begin{proof}
\proofstep{The spectral set}
For $E\notin\spec(Q)$, \cref{cor:criterion} and Kesten's spectrum give
\[
 E\in\spec(J_v)
 \quad\Longleftrightarrow\quad
 R_v(E)\in[-\sk,\sk].
\]
The remaining energies $\mu_i$ are eigenvalues by
\cref{cor:tree-persistence}.

\proofstep{The bands}
Fix $t\in[-\sk,\sk]$. At the cell energies,
\[
 R_v(\mu_i)-t=-k\eps_i-t,\qquad
 \eps_i=(-1)^{i-1},\qquad |t|\le\sk<k.
\]
These values alternate in sign. Together with the positive leading
coefficient of the degree-$(m+1)$ polynomial $R_v$, they give a root
of $R_v(E)=t$ in every component of
$\R\setminus\{\mu_1,\ldots,\mu_m\}$, including the two exterior ones.
The degree allows no further roots.

On this preimage, \cref{lem:R}(e) gives
\[
 \ell(E)^{-1}R_v'(E)\ge1.
\]
The roots are therefore simple. The implicit function theorem gives
one continuous, strictly monotone inverse branch for each component.
Its image of $[-\sk,\sk]$ is a compact interval, and these $m+1$
intervals are disjoint and avoid the cell energies.

\proofstep{Absolute continuity in the band interiors}
The base Green function is
\[
 G_{J_v}(z;x,x)
 =\ell(z)\int_{-\sk}^{\sk}\frac{\varrho_k(s)}{s-R_v(z)}\,\mathrm ds.
\]
Fix a band $[a_j,b_j]$ and a compact interval $I_0\subset(a_j,b_j)$.
Then $R_v(I_0)$ is a compact subset of $(-\sk,\sk)$. On $I_0$ the
function $\ell$ is bounded and $|R_v'|$ is bounded away from zero.
The Cauchy transform of the Kesten--McKay density is uniformly bounded
as its argument approaches $R_v(I_0)$ from either half-plane.
Consequently, for some $y_0>0$,
\[
 \sup_{E\in I_0,\,0<y<y_0}
       |G_{J_v}(E+iy;x,x)|<\infty.
\]
The measure-theoretic fact used here is that a uniform bound on the
imaginary part of a Borel transform above each compact subinterval
of an open set implies absolute continuity there, with locally
bounded density. Indeed, integrate the bound over an interval and
apply Stieltjes inversion \cite[Theorem~B.2 and Lemma~B.7]{Teschl00} to obtain
$\mathsf s_x^v((a,b))\le C(b-a)/\pi$.
More explicitly, $\ell^{-1}R_v'>0$ gives
$\operatorname{sgn}R_v'=\operatorname{sgn}\ell$, and hence
\[
 \frac{\mathrm d\mathsf s_x^v}{\mathrm dE}(E)
      =|\ell(E)|\varrho_k(R_v(E))
\]
in the band interiors.

\proofstep{Edges and cell energies}
An eigenvector at a band edge would give, by Schur reconstruction,
a nonzero adjacency eigenvector at $\pm\sk$. Since $A$ has no point
spectrum, this is impossible. The finitely many band edges
cannot carry singular continuous measure. At each $\mu_i$, the base
point mass is zero. Finally, base cyclicity from \cref{prop:reducing}
passes absolute continuity to all of $\cF^\perp$.
\end{proof}

\subsection{Closed potential sets}\label{sec:spectrum}
In this subsection $G_0=\Tk$ with $k\ge3$.
The constant-potential spectra will serve as comparison sets. We describe
their union by fixing an energy and finding the constant potentials whose
spectra contain it.

\begin{definition}[Potential windows]\label{def:window}
For every nonempty $S\subset\R$ put
$\Sigma(S)=\bigcup_{v\in S}\spec(J_v)$.  For $E\in\R\setminus\spec(Q)$, the
\emph{potential window} at $E$ is
\[
\cW(E)=\{v\in\R:\ \abs{R(E)-v\ell(E)}\le\sk\}
=\Bigl[\frac{R(E)}{\ell(E)}-\frac{\sk}{\abs{\ell(E)}},\ \frac{R(E)}{\ell(E)}+\frac{\sk}{\abs{\ell(E)}}\Bigr].
\]
\end{definition}

By \cref{cor:clean}, $E\in\spec(J_v)\setminus\spec(Q)$ if and only if $v\in\cW(E)$.  Hence
\begin{equation}\label{eq:Sigma-window}
\Sigma(S)=\spec(Q)\cup\{E\notin\spec(Q):\ \cW(E)\cap S\ne\emptyset\}\qquad(S\ne\emptyset).
\end{equation}
The window is centered at $R(E)/\ell(E)$ and has radius $\sk/\abs{\ell(E)}$.  As $E\to\mu_i$, the modulus
of the center and the radius both diverge, but
\begin{equation}\label{eq:window-escape}
\frac{\abs{R(E)}}{\abs{\ell(E)}}-\frac{\sk}{\abs{\ell(E)}}=\frac{\abs{R(E)}-\sk}{\abs{\ell(E)}}\longrightarrow+\infty,
\end{equation}
because $\abs{R(\mu_i)}=k>\sk$ and $\ell(\mu_i)=0$.
By \eqref{eq:window-escape}, only large constant potentials can
produce additional spectral points close to a cell energy. The cell
energy itself persists as an eigenvalue.

\begin{figure}[!htbp]
\centering
\includegraphics[width=\textwidth,height=0.73793103448\textwidth]{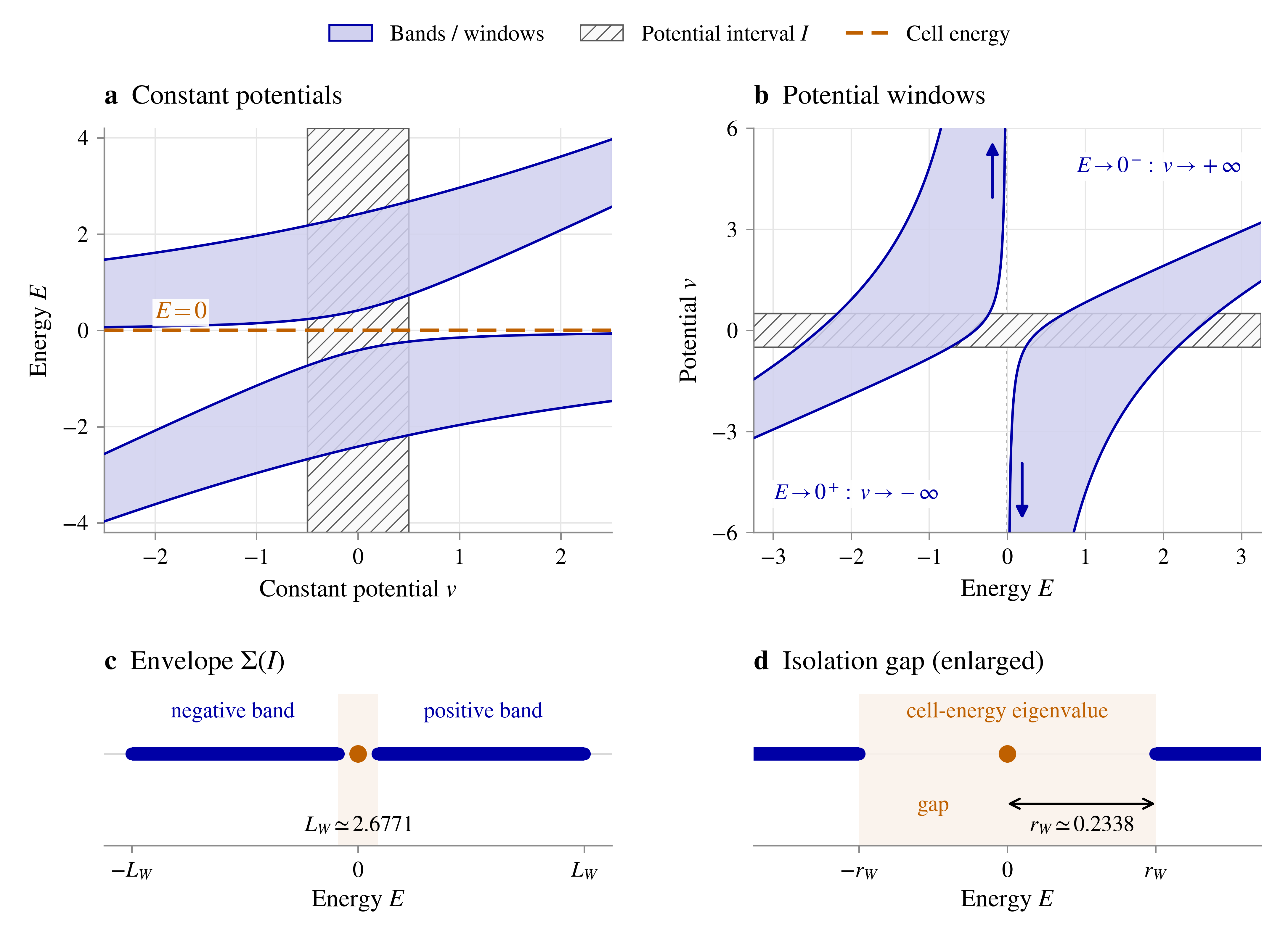}
\caption{One-site cell on $\mathbb T_3$ with $\alpha=1$ and
$I=[-0.5,0.5]$. Panels (a)--(d) show the constant-potential bands,
the potential windows, the envelope $\Sigma(I)$ and the two gaps
adjacent to the persistent cell energy $0$. See \cref{ex:m1-radius}.}
\label{fig:phase}
\end{figure}

\begin{example}[One-site envelopes and isolation]\label{ex:m1-radius}
For $Q=[b]$, $\alpha>0$ and $I=[v_-,v_+]$, \cref{ex:m12,cor:clean} give the band condition
\[
 E\in\spec(J_v),\quad E\ne b
 \quad\Longleftrightarrow\quad
 (E-v)(E-b)\in\alpha^2[k-\sk,k+\sk].
\]
For a fixed potential $v$, let $d_1^+(v)$ and $d_1^-(v)$ denote the
distances from $b$ to the nearest bands on the right and on the left,
respectively. Solving the quadratic at the lower band parameter gives
\[
 d_1^\pm(v)=\frac{\sqrt{(b-v)^2+4\alpha^2(k-\sk)}\mp(b-v)}{2}.
\]
Since $d_1^+(v)$ increases and $d_1^-(v)$ decreases with $v$, the
distance from $b$ to the rest of the envelope is
\[
 r_1(I)=\min\{d_1^+(v_-),d_1^-(v_+)\}.
\]
For $k=3$, $b=0$, $\alpha=1$ and $I=[-W,W]$, put $r_W=r_1(I)$. Then
\begin{equation}\label{eq:one-site-envelope}
\begin{gathered}
 \Sigma([-W,W])=[-L_W,-r_W]\cup\{0\}\cup[r_W,L_W],\qquad W\ge0,\\
 r_W=\frac{\sqrt{W^2+4(3-2\sqrt2)}-W}2,\qquad
 L_W=\frac{\sqrt{W^2+4(3+2\sqrt2)}+W}2.
\end{gathered}
\end{equation}
Indeed, solve $E^2-vE-3=t$ to obtain
$E_\pm(v,t)=(v\pm\sqrt{v^2+4(3+t)})/2$.
Both branches increase with $v$, while $E_+$ increases and $E_-$
decreases with $t$. Their extrema over
$[-W,W]\times[-2\sqrt2,2\sqrt2]$ give the four band edges.
For $W=0.5$, $r_W\approx0.2338$ and $L_W\approx2.6771$.
Moreover $r_W\sim(3-2\sqrt2)/W$ as $W\to\infty$, in agreement
with \cref{prop:radius}. By \cref{prop:inverse-gap}, $r_W$ is a
guaranteed isolation radius whenever $\spec(B)\subset[-W,W]$.

Figure~\ref{fig:phase} illustrates \eqref{eq:one-site-envelope}. It shows the
constant-potential bands $|E^2-vE-3|\le2\sqrt2$, the windows
$\cW(E)=[E-3/E-2\sqrt2/|E|,E-3/E+2\sqrt2/|E|]$ for $E\ne0$,
the envelope obtained by restricting $v$ to $I$, and the two gaps
adjacent to $0$. Persistence supplies the eigenvalue at $0$.
\end{example}

\begin{lemma}[Closed envelopes and extreme potentials]\label{lem:two-point}
For every nonempty closed $S\subset\R$, the set $\Sigma(S)$ is
closed, and it is compact when $S$ is compact. For $v_-\le v_+$,
\[
\Sigma([v_-,v_+])=\spec(J_{v_-})\cup\spec(J_{v_+})\cup\{E\notin\spec(Q):\ R_{v_-}(E)\,R_{v_+}(E)\le0\}.
\]
In particular $\Sigma([v_-,v_+])$ is a finite union of compact intervals and points, cut out by polynomial
inequalities.  Similarly,
\[
\Sigma([v_-,\infty))=\spec(Q)\cup\{E:\ \ell(E)>0,\ R_{v_-}(E)\ge-\sk\}\cup\{E:\ \ell(E)<0,\ R_{v_-}(E)\le\sk\},
\]
the case $(-\infty,v_+]$ is symmetric, and $\Sigma(\R)=\R$.
\end{lemma}

\begin{proof}
\proofstep{Closedness and compactness}
Let $E_n\in\Sigma(S)$ converge to $E\notin\spec(Q)$. For all large $n$,
choose $v_n\in S$ and $t_n\in[-\sk,\sk]$ with
$R(E_n)=t_n+\ell(E_n)v_n$. Since $\ell(E)\ne0$, the $v_n$ are bounded.
A subsequence converges to $v\in S$, and then a further subsequence
has $t_n\to t\in[-\sk,\sk]$. Hence $R(E)=t+\ell(E)v$.
Limits in $\spec(Q)$ are included in the envelope by definition.
If $S$ is compact, the degree of $R$ exceeds that of $\ell$ by one,
so $|R(E)|>\sk+|\ell(E)|\max_{v\in S}|v|$ for sufficiently large
$|E|$. This proves compactness.

\proofstep{Extreme potentials}
Fix $E\notin\spec(Q)$ and abbreviate
$t_-=R_{v_-}(E)$ and $t_+=R_{v_+}(E)$.
As $v$ varies in $[v_-,v_+]$, the affine function
\[
 v\longmapsto R(E)-v\ell(E)
\]
traverses the segment between $t_-$ and $t_+$. That segment meets
$[-\sk,\sk]$ exactly when
\[
 |t_-|\le\sk,\qquad\text{or}\qquad
 |t_+|\le\sk,\qquad\text{or}\qquad t_-t_+\le0.
\]
The last condition says that the segment contains zero. This proves
the first formula. Polynomial inequalities give a finite union of
intervals and points. The leading term of $R_v$ gives boundedness
uniformly for bounded $v$.

For the half-line $[v_-,\infty)$, the image is a ray starting at $t_-$
and directed according to $-\operatorname{sgn}\ell(E)$. Its intersection
with $[-\sk,\sk]$ is equivalent to
\[
 t_-\ge-\sk\quad\text{if }\ell(E)>0,
 \qquad t_-\le\sk\quad\text{if }\ell(E)<0.
\]
Finally, choosing $v=R(E)/\ell(E)$ puts every off-cell energy in
some $\spec(J_v)$. The cell energies belong to every constant-potential spectrum,
so $\Sigma(\R)=\R$.
\end{proof}

\subsubsection*{Deterministic inclusion and isolation}
By \cref{lem:two-point}, the envelope in \cref{def:window} is closed
when $S$ is closed. The comparison uses only $\spec(B)$ and $\norm A$,
so it also applies to unbounded $B$.

\begin{theorem}[Spectral inclusion for closed potential sets]\label{thm:inclusion}
Let $G_0=\Tk$, $k\ge3$, and let $B$ be self-adjoint on $\ell^2(V_0)$.
If $S\subset\R$ is nonempty and closed and $\spec(B)\subset S$, then
\[
 \spec(J_B)\subset\Sigma(S)=\bigcup_{v\in S}\spec(J_v).
\]
The set $S$ may be disconnected or unbounded. For a real multiplication
potential one may take
$S=\overline{\{V_x:x\in V_0\}}=\spec(M_V)$. Replacing this set by its
closed convex hull may enlarge the enclosure.
\end{theorem}

\begin{proof}

Suppose $E\in\R\setminus\Sigma(S)$. Then $\ell(E)\ne0$. Put $t=R(E)$.
The set $\ell(E)S$ is closed, so it contains a point nearest to $t$.
By \eqref{eq:Sigma-window} the potential window misses $S$, so
\[
 \dist(t,\ell(E)S)>\sk\ge\|A\|.
\]
The self-adjoint operator $B_E=\ell(E)B-tI$ on $\Dom(B)$ has a
bounded inverse with $\|B_E^{-1}\|\le 1/\dist(t,\ell(E)S)$. We factor
\[
 A+\ell(E)B-tI=(I+AB_E^{-1})B_E
 \quad\text{on }\Dom(B).
\]
Since $\|AB_E^{-1}\|<1$, the left factor is invertible by the Neumann
series. The inverse of the full operator
is $B_E^{-1}(I+AB_E^{-1})^{-1}$, which maps into $\Dom(B)$.
Thus \cref{cor:criterion} gives $E\notin\spec(J_B)$. The cell energies
already belong to $\Sigma(S)$. Finally, the spectrum of a real
multiplication operator on a counting-measure space is the closure of
its values.
\end{proof}

\begin{example}[A disconnected potential set]\label{ex:closed-envelope}
For $Q=[0]$, $\alpha=1$ and $k=3$, put
$S=\{-2,2\}$ and $a_\pm=\sqrt{4\pm2\sqrt2}$.
The envelope $\Sigma(S)$ has the additional open gaps
\[
 (a_+-1,1+a_-),\qquad (-1-a_-,1-a_+),
\]
approximately $(1.6131,2.0824)$ and $(-2.0824,-1.6131)$, which are
filled by $\Sigma([-2,2])$. Indeed, the four constant-potential band intervals are
\[
 [-1-a_+,-1-a_-],\quad[1-a_+,1-a_-],\quad
 [a_--1,a_+-1],\quad[1+a_-,1+a_+],
\]
together with the cell energy $0$. Thus every two-valued potential
with values in $S$ has these two additional spectral gaps. This is a
deterministic assertion and does not require a probability law.
\end{example}

\subsubsection*{The optimal radius}
By \cref{ex:geometry}, boundedness of the base operator characterizes
isolation on $\Tk$ for $k\ge3$. For a bounded real potential $V$ and
$\beta\in\R$, a norm estimate on the common reducing complement gives
\[
 \dist(\mu_i,\spec(J_V^\perp))
 \ge \dist(\mu_i,\spec(J_\beta^\perp))-\|V-\beta\|_\infty .
\]
This lower bound can be negative. To find a sharp positive radius
for all base operators with spectrum in a given compact interval,
we use the inverse on $\cF_i^\perp$ to compare $d_i(B)$ with
$d_i(v_-)$ and $d_i(v_+)$.

\begin{corollary}[Optimal isolation radius on the tree]\label{cor:isolation}
Let $G_0=\Tk$ with $k\ge3$ and $I=[v_-,v_+]$. Then
\begin{equation}\label{eq:optimal-radius}
 \begin{aligned}
 r_i(I)&\eqdef\dist\bigl(\mu_i,\Sigma(I)\setminus\{\mu_i\}\bigr)\\
 &=\inf_{\substack{B=B^*\\ \spec(B)\subset I}}d_i(B)
 =\min\{d_i(v_-),d_i(v_+)\}>0 .
 \end{aligned}
\end{equation}
If $\spec(B)\subset I$ and $0<r\le r_i(I)$, then
$E_{J_B}((\mu_i-r,\mu_i+r))=\Pi_i$.
\end{corollary}

\begin{proof}
By definition of the union $\Sigma(I)$,
$r_i(I)=\inf_{v\in I}d_i(v)$. Since $\lambda_i=k-\sk>0$,
\cref{prop:inverse-gap} gives $d_i(B)\ge\min\{d_i(v_-),d_i(v_+)\}$
for every admissible $B$. Both extreme potentials $v_-$ and $v_+$
are admissible, so the minimum is attained.
This proves \eqref{eq:optimal-radius}, with positivity from
\cref{ex:geometry}. The stated open interval contains no other
spectral point, so \cref{prop:eigenprojection} gives the projection
identity.
\end{proof}

\begin{proposition}[Large-window asymptotics of the isolation radius]\label{prop:radius}
Let $G_0=\Tk$ with $k\ge3$, fix $\beta\in\R$, and let
$I=[v_-,v_+]$ be a compact interval with $v_{\max}\eqdef\max_{v\in I}|v|>0$.
For $W>0$ put $I_W=\beta+WI$. Then
\[
\lim_{W\to\infty}W\,r_i(I_W)=\frac{\alpha^2\psi_i(1)^2\,(k-\sk)}{v_{\max}}.
\]
If $0\in I$, then $W\mapsto r_i(I_W)$ is non-increasing.
\end{proposition}

\begin{proof}
By \eqref{eq:inverse-affine} and the reverse triangle inequality,
\[
 \left|\frac{1}{d_i(v)}-\frac{|v|}{\alpha^2w_i(k-\sk)}\right|
 =\left|\norm{\mathcal G_i(v)}-|v|\norm{Z_iZ_i^*}\right|
 \le \norm{\mathcal G_i(0)} .
\]
Maximizing $1/d_i(v)$ over $v\in\{\beta+Wv_-,\beta+Wv_+\}$
and applying \eqref{eq:optimal-radius} gives
\[
 \frac{1}{r_i(I_W)}
 =\frac{\max_{v\in I_W}|v|}{\alpha^2w_i(k-\sk)}+O(1)
 =\frac{W v_{\max}}{\alpha^2w_i(k-\sk)}+O(1).
\]
This proves the limit. If $0\in I$, the intervals $I_W$
increase with $W$, so their envelopes increase and $r_i(I_W)$ is
non-increasing.
\end{proof}

Together, \cref{thm:inclusion,cor:isolation,prop:radius} prove
\cref{main:isolation}.

\section{Balanced and unbalanced cell decorations}\label{sec:variants}
The persistence argument uses only the equation at the common energy
and the equal magnitudes with which the corresponding cell mode
couples to the two endpoints. We formulate this balance condition for cells that vary
from edge to edge. Solving \eqref{eq:solve-cell} also requires uniform
separation from the other cell energies, which may fail for varying
cells. Bounded changes of gauge and an interface on the line complement
the analysis of mosaic models in the companion manuscript
\cite{JacobiChains}. A radial family shows how
unequal endpoint weights affect persistence.
\subsection{Balanced decorations}\label{sec:decorations}
For each edge $e$, let $Q_e$ be an $m_e\times m_e$ Hermitian
tridiagonal matrix with nonzero off-diagonal entries, and assume
$\sup_e\norm{Q_e}<\infty$. Let $a_{e,u},a_{e,w}\in\C\setminus\{0\}$
be the endpoint couplings, with $\sup|a_{e,\cdot}|<\infty$.
The coupling operator is
\[
 (X_{\mathrm{dec}}f)_e
   =a_{e,u}f(u_e)\mathbf e_1+a_{e,w}f(w_e)\mathbf e_{m_e}.
\]
To allow different cell lengths, put
$\mathcal H_1^{\mathrm{dec}}\eqdef\bigoplus_{e\in E_0}\C^{m_e}$
and $D_{\mathrm{dec}}\eqdef\bigoplus_{e\in E_0}Q_e$.
On $\ell^2(V_0)\oplus\mathcal H_1^{\mathrm{dec}}$ define
\[
 J^{\mathrm{dec}}_B\eqdef
 \begin{pmatrix}B&X_{\mathrm{dec}}^*\\X_{\mathrm{dec}}&D_{\mathrm{dec}}\end{pmatrix},
 \qquad
 \mathcal D(J^{\mathrm{dec}}_B)\eqdef
 \mathcal D(B)\oplus\mathcal H_1^{\mathrm{dec}}.
\]
The uniform bounds and the degree bound make both $D_{\mathrm{dec}}$
and $X_{\mathrm{dec}}$ bounded, so \cref{lem:sa} applies verbatim.

Suppose $\mu\in\bigcap_e\spec(Q_e)$.  As in \cref{lem:chain}, $\mu$ is a simple eigenvalue of each
$Q_e$, with a normalized eigenvector $\psi_e$ such that $\psi_e(1)\ne0\ne\psi_e(m_e)$.  Put
\[
\begin{aligned}
 \tau(u_e,e)&=\overline{a_{e,u}}\psi_e(1),&
 \tau(w_e,e)&=\overline{a_{e,w}}\psi_e(m_e),\\
 (N_\tau c)(x)&=\sum_{e\ni x}\tau(x,e)c_e.
\end{aligned}
\]
The decoration is \emph{balanced at $\mu$} when
\[
 t_e\eqdef|\tau(u_e,e)|=|\tau(w_e,e)|\qquad(e\in E_0).
\]
Balance concerns only the cell mode $\psi_e$ at the common energy
$\mu$ on each edge $e$. Reflection symmetry and endpoint couplings of
equal magnitude suffice for balance, but neither is required.

\begin{proposition}[Balanced decorations]\label{prop:balanced}
Let $G_0$ be infinite, connected and of bounded degree, and let the decoration be balanced at $\mu$.
Then for every self-adjoint $B$ on $\ell^2(V_0)$,
\[
\Ker(J^{\mathrm{dec}}_B-\mu)=\bigl\{(0,(c_e\psi_e)_e):\ c\in\ell^2(E_0),\ N_\tau c=0\bigr\},
\]
which is independent of $B$.  If, moreover, $G_0=\Tk$ with $k\ge3$ and $0<\inf_et_e\le\sup_et_e<\infty$,
then $\Ker N_\tau=\diag(t_e)^{-1}U_E^{-1}\Ker N$, where $U_E$ is the diagonal unitary of
\cref{rem:gauge} for the phases $\zeta(x,e)=\tau(x,e)/t_e$.  In particular, this kernel is infinite dimensional and
contains no nonzero finitely supported vector.
\end{proposition}

\begin{proof}
Let $(f,\eta)$ be an eigenvector at $\mu$, with $\eta=(\eta_e)_e$.
The equation on each cell is
\[
 (Q_e-\mu)\eta_e
 =-a_{e,u}f(u_e)\mathbf e_1-a_{e,w}f(w_e)\mathbf e_{m_e}.
\]
Pairing with $\psi_e$ gives
\[
 \overline{\tau(u_e,e)}f(u_e)
   +\overline{\tau(w_e,e)}f(w_e)=0.
\]
Balance makes $|f|$ constant on the connected infinite graph.
Square summability forces $f=0$, so $\eta_e=c_e\psi_e$ and the base
equation is $N_\tau c=0$. Conversely, any square-summable $c$ satisfying
this equation gives an eigenvector with zero base component.

On the regular tree, we can then remove the endpoint phases and weights.
Write $\tau(x,e)=t_e\zeta(x,e)$ with $|\zeta(x,e)|=1$.
The tree gauge of \cref{rem:gauge} yields
\[
 N_\tau=U_VNU_E\diag(t_e),\qquad
 \Ker N_\tau=\diag(t_e)^{-1}U_E^{-1}\Ker N.
\]
The bounds on $t_e$ make $U_E\diag(t_e)$ boundedly invertible. Since this
map preserves supports, \cref{prop:kerN} gives both infinite dimension
and the absence of nonzero finite-support vectors.
\end{proof}

\begin{example}[Balanced cells]\label{ex:decorations}
The following decorations are balanced. Under the uniform bounds in
\cref{sec:decorations}, \cref{prop:balanced} gives an infinite-dimensional eigenspace on $\Tk$, $k\ge3$,
when $\inf_e t_e>0$.
\begin{enumerate}[(a)]
\item \emph{Edge-dependent symmetric cells.}  Let each $Q_e$ be real and reflection symmetric, with
equal couplings $a_{e,u}=a_{e,w}=\alpha_e>0$, and let $\mu$ be a common eigenvalue.  Then
$t_e=\alpha_e\abs{\psi_e(1)}$.
\item \emph{Magnetic phases.}  Take $Q_e=Q$ and $a_{e,u}=\alpha e^{i\varphi_e}$,
$a_{e,w}=\alpha e^{i\varphi'_e}$ with arbitrary phases.  The decoration is balanced at every $\mu_i$.
\item \emph{Random cell lengths.}  Let $Q_e$ be the free cell (zero diagonal, unit off-diagonal) of odd
length $m_e=2j_e+1\le m_{\max}$, with couplings $\alpha$ at both ends.  Every $Q_e$ has the eigenvalue $0$, with
$\psi_e=(j_e+1)^{-1/2}(1,0,-1,0,1,\dots)$, so $\abs{\psi_e(1)}=\abs{\psi_e(m_e)}$ and
$t_e\ge\alpha((m_{\max}+1)/2)^{-1/2}$.  Hence, on $\Tk$ with $k\ge3$, for \emph{every} choice of odd lengths,
random or not, and every self-adjoint $B$, the energy $0$ is an eigenvalue of infinite multiplicity.
Its eigenspace depends on the lengths but not on $B$.
\end{enumerate}
\end{example}

\subsection{Bounded changes of gauge and an interface on the line}
We next consider the two-sided line. Identify both its vertices and
its edges with $\Z$, with edge $n$ joining $n$ to $n+1$.
The cells may vary as in \cref{sec:decorations}. We first show that
bounded invertible changes of the incidence map at the common cell energy preserve the
essential spectral point without creating an eigenvector.

\begin{proposition}[Bounded gauge factors]\label{prop:bounded-gauge}
Suppose the matrices $Q_n$ and endpoint couplings are uniformly bounded,
and the cells share a simple eigenvalue $\mu$ with normalized
eigenvectors $\psi_n$. Let $N_\tau$ be the endpoint map at the common cell energy
\[
 (N_\tau c)_n=\tau(n,n)c_n+\tau(n,n-1)c_{n-1},
\]
using the endpoint coefficients from \cref{sec:decorations}.
Suppose that for one $\eps\in\{1,-1\}$,
\[
 N_\tau=D_gN_\eps D_c,\qquad (N_\eps c)_n=c_n+\eps c_{n-1},
\]
where $D_g,D_c$ are diagonal multiplication operators, and both they and
their inverses are bounded. Then, for every self-adjoint base operator
$B$, the energy $\mu$ lies in the essential spectrum of
$J_B^{\mathrm{dec}}$ and is not an eigenvalue.
No uniform separation from the other cell energies is required.
\end{proposition}

\begin{proof}
Let $U_\mu\colon\ell^2(\Z)\to\Hil_1^{\mathrm{dec}}$ be the isometry
$U_\mu c=(c_n\psi_n)_n$. An eigenvector $(f,\eta)$ at $\mu$ must
satisfy $N_\tau^*f=0$. Both $N_\eps$ and $N_\eps^*$ are injective on
$\ell^2(\Z)$, since every solution of either homogeneous equation has
constant modulus. The bounded invertible factors therefore imply
$f=0$. Simplicity gives $\eta=U_\mu c$, and the base equation
$N_\tau c=0$ then forces $c=0$.

Let
$u_n=\sin(\pi n/(L+1))$ for $1\le n\le L$ and zero otherwise, and
put $\phi_n=(-\eps)^n u_n$. Summing the squared first differences,
or using the first Dirichlet eigenvector of the discrete Laplacian,
gives
\[
 \frac{\|N_\eps\phi\|}{\|\phi\|}
      =2\sin\frac{\pi}{2(L+1)}.
\]
For $c=D_c^{-1}\phi$, the vector $(0,U_\mu c)$ belongs to every block
domain, and
\[
 (J_B^{\mathrm{dec}}-\mu)(0,U_\mu c)=(N_\tau c,0),\qquad
 \frac{\|N_\tau c\|}{\|c\|}
 \le2\|D_g\|\|D_c\|\sin\frac{\pi}{2(L+1)}.
\]
Translate the supports to pairwise disjoint intervals escaping to
infinity, let $L\to\infty$, and normalize. The diagonal multipliers
preserve supports, and the bound is uniform. Thus the normalized
vectors converge weakly to zero while their residual norms tend to
zero. Weyl's criterion gives the required essential spectral point.
\end{proof}

In the next example the endpoint ratios on the
two half-lines select a single square-summable inserted mode.

\begin{proposition}[A robust interface state]\label{prop:interface}
Let each cell consist of a single vertex with diagonal entry $b$. Couple base
vertex $n$ to cell $n$ with strength $1$, and cell $n$ to base vertex
$n+1$ with strength
\[
 r_n=\begin{cases}r_->1,&n<0,\\0<r_+<1,&n\ge0.\end{cases}
\]
For every self-adjoint $B$ on the base, the eigenspace at $b$ is
one-dimensional and has zero base component. With normalization
$c_0=1$, its inserted amplitudes are
\[
 c_n=(-r_+)^n\quad(n\ge0),\qquad
 c_{-j}=(-r_-)^{-j}\quad(j\ge1),
 \qquad
 \|c\|^2=\frac1{1-r_+^2}+\frac1{r_-^2-1}.
\]
\end{proposition}

\begin{proof}
At the energy $b$, the inserted equation is $f_n+r_nf_{n+1}=0$.
On the right it gives $f_n=(-r_+^{-1})^n f_0$. Square summability
therefore forces $f_0=0$, and the recurrence forces $f=0$ everywhere.
We are left with the base equation $c_n+r_{n-1}c_{n-1}=0$, which
gives the two displayed tails. Summing their squared norms as geometric
series gives the stated norm. The resulting vector $(0,c)$ belongs to
the domain and is an eigenvector for every $B$. The first-order
recurrence determines it uniquely up to scale.
\end{proof}

The interface mode is possible because its two asymptotic recurrences
decay in opposite directions. It cannot be obtained from ordinary
line incidence by bounded invertible diagonal factors, as
\cref{prop:bounded-gauge} shows.

\begin{remark}[Magnetic phases]\label{prop:magnetic}
On a connected graph, let $H_{xy}=a_{xy}e^{i\varphi_{xy}}$ on each edge,
where $a_{xy}>0$ and $\varphi_{yx}=-\varphi_{xy}$. A diagonal unitary
$(Uf)(x)=e^{i\chi_x}f(x)$ gives $(U^*HU)_{xy}=a_{xy}$ exactly when
$\chi_y-\chi_x=-\varphi_{xy}$ modulo $2\pi$ on every edge. Such phases
exist precisely when the sum of the $\varphi_{xy}$ around every cycle
vanishes modulo $2\pi$ (zero flux). Indeed, summing the differences
proves necessity, and assigning the phases along a spanning tree proves
sufficiency. On the line one simply takes $\chi_{j+1}-\chi_j=-\varphi_{j,j+1}$.
For a decorated operator the gauge $U=U_0\oplus U_1$ changes the base block
to $U_0^*BU_0$ on $U_0^*\Dom(B)$. A multiplication operator is unchanged.
\end{remark}

\subsection{Where persistence fails}
\begin{remark}[Persistence and disorder]\label{rem:disorder}
The weak-disorder calculations in \cite{MP26,PB25} track spectral
features that remain visible after perturbation. A narrow peak in the density of states
can survive broadening without giving an atom at the original energy.
In \cref{thm:persistence} the spectral projection at $\mu_i$ itself
is independent of $B$, with no smallness assumption. Indeed, the
perturbation acts only where every vector in the eigenspace vanishes.
Even for an unbalanced cell, a mode with zero base component survives
changes of $B$. Balance rules out additional eigenvectors with a
nonzero base component on an infinite connected graph.
\end{remark}

\begin{remark}[Potentials on the cells]\label{rem:shift}
\Cref{thm:persistence} permits arbitrary changes of the self-adjoint
base operator. Changing the potentials on the cells can move the
cell energies. A uniform shift $\beta_{\rm cell}$ on
all inserted vertices replaces $Q$ by $Q+\beta_{\rm cell}I$. Each cell
energy moves to $\mu_i+\beta_{\rm cell}$ with the same eigenvectors. Edge-dependent shifts can destroy the common cell
energy. For instance, shifting two cells by amounts whose difference
exceeds $\max\spec(Q)-\min\spec(Q)$ makes their Dirichlet spectra
disjoint.
\end{remark}

Unequal endpoint magnitudes also change the cell-energy eigenspace.
In the following radial example the base component and the inserted
amplitudes satisfy different square-summability conditions.

\begin{proposition}[An unbalanced radial decoration]\label{prop:radial}
Let $k\ge2$, put $q=k-1$, fix $o\in V_0$, and write $\abs x=d(o,x)$.  Subdivide each edge of $\Tk$ once with $Q=[b]$.
For the edge $e=\{u,w\}$ with $\abs w=\abs u+1$, join its inserted vertex to $u$ with weight
$\alpha_{\rm in}>0$ and to $w$ with weight $\alpha_{\rm out}>0$, and put
$\theta=\alpha_{\rm out}/\alpha_{\rm in}$.  Let $J^{\rm rad}_V$ be the resulting operator with a bounded
real base potential $V$.
\begin{enumerate}[(i)]
\item If $\theta^2<q$, then $\Ker(J^{\rm rad}_V-b)$ consists of vectors
supported on the inserted vertices and does not depend on $V$.
Its dimension is infinite for $k\ge3$ and equals one for $k=2$.
\item If $\theta^2=q$, then $b$ is not an eigenvalue of $J^{\rm rad}_V$ for any $V$.
\item If $\theta^2>q$, then $b$ is a simple eigenvalue of $J^{\rm rad}_b$ (that is, $V\equiv b$), with
eigenvector $(f_*,0)$, $f_*(x)=(-\theta)^{-\abs x}$, whose base component is nonzero.  On the other
hand, $b$ is not an eigenvalue of $J^{\rm rad}_v$ for any constant $v\ne b$.
\end{enumerate}
Assertions (i) and (ii) remain valid when the base multiplication operator
is replaced by an arbitrary self-adjoint $B$ on $\ell^2(V_0)$.
\end{proposition}

\begin{proof}
\proofstep{The two component equations}
For $x\ne o$, write $e(x)$ for the edge to its parent. Define
\[
 (N_{\rm rad}c)(x)
 =\alpha_{\rm out}c_{e(x)}
    +\alpha_{\rm in}\sum_{e\text{ child edge of }x}c_e,
\]
with the first term omitted at the root. For an eigenvector $(f,\eta)$
at $b$, write $c_e=\eta_e$ since each cell has a single vertex.
The inserted equation gives
\[
 f(w)=-\theta^{-1}f(u),\qquad
 f=f(o)f_*,\qquad f_*(x)=(-\theta)^{-|x|}.
\]
The base equation is
\[
 (V-b)f+N_{\rm rad}c=0.
\]
Counting vertices on spheres shows exactly when the possible base
component is square summable.
\[
 \norm{f_*}^2
 =1+k\sum_{n\ge1}q^{n-1}\theta^{-2n}<\infty
 \quad\Longleftrightarrow\quad\theta^2>q.
\]

\proofstep{Vanishing of the edge kernel for $\theta^2\ge q$}
Suppose $N_{\rm rad}c=0$, and put
$\mathsf m_n=\sum_{|e|=n}|c_e|^2$, where $|e|$ is the depth of its child.
At a nonroot vertex,
\[
 \sum_{e\text{ child of }x}c_e=-\theta c_{e(x)},
 \qquad
 \sum_{e\text{ child of }x}|c_e|^2
       \ge\frac{\theta^2}{q}|c_{e(x)}|^2.
\]
Summing over one generation gives
\[
 \mathsf m_{n+1}\ge\frac{\theta^2}{q}\mathsf m_n.
\]
If $\theta^2\ge q$, any nonzero generation forces a divergent sum
$\sum_n\mathsf m_n$. Hence the square-summable kernel is zero.

\proofstep{Edge modes for $\theta^2<q$} First suppose $k\ge3$. At a vertex $x$, put $1$ and $-1$ on two child edges, zero on its
parent edge, and zero outside the descendant subtrees. Recursively
split a parent coefficient $s$ into $q$ equal child coefficients
$-\theta s/q$. Each descendant vertex then satisfies
\[
 \alpha_{\rm out}s
   +\alpha_{\rm in}q\left(-\frac{\theta s}{q}\right)=0,
 \qquad \mathsf m_{n+1}=\frac{\theta^2}{q}\mathsf m_n.
\]
The resulting vector is square summable. To see that vectors rooted
at distinct vertices are linearly independent, consider a finite
relation and choose a root of minimal depth. Its child edges are not
reached by any other chosen root of that depth or greater depth.

For $k=2$, only the root has two child edges. Their coefficients must sum
to zero. Along each ray every subsequent coefficient is $-\theta$ times
its predecessor. The two initial coefficients therefore determine exactly
one square-summable direction when $\theta^2<q=1$.

\proofstep{The three regimes} If $\theta^2<q$, the base component vanishes and the edge kernels just
constructed give the dimensions in (i). If $\theta^2=q$, both possible components vanish,
which gives (ii). In these two regimes the base component must vanish,
so the same conclusions hold for any self-adjoint $B$. Indeed, $(0,c)$
always belongs to the block-operator domain and $B0=0$.

Assume $\theta^2>q$. Then
\[
 N_{\rm rad}^*f_*=0,\qquad \Ker N_{\rm rad}=\{0\}.
\]
For $V\equiv v$ and $f=\varsigma f_*$, pairing the base equation with $f_*$ gives
\[
 \varsigma(v-b)\norm{f_*}^2=0.
\]
If $v\ne b$, both $\varsigma$ and $c$ vanish. If $v=b$, the only freedom is
the scalar $\varsigma$, giving the simple eigenspace in (iii).
\end{proof}

\begin{proposition}[Radial solvability and the root atom]\label{prop:radial-potential}
In the setting of \cref{prop:radial}, assume $\theta^2>q$ and let $V$
be any bounded real potential. Then $b$ is an eigenvalue if and only if
\[
 \sum_{x\in V_0}(V_x-b)\theta^{-2|x|}=0.
\]
When it exists, the eigenspace is one-dimensional. For $V\equiv b$,
the spectral measure at the root has the atom
\[
 \mathsf s_o^{\rm rad}(\{b\})=\frac{\theta^2-q}{\theta^2+1}.
\]
These assertions include $k=2$, where $q=1$.
\end{proposition}

\begin{proof}
Identify each edge with its nonroot child. Let $P_{\ne o}$ restrict
the output to the nonroot vertices. Define the child sum by
$(A_{\rm ch}c)(x)=\sum_{e\text{ child of }x}c_e$ for $x\ne o$.
Each sum has $q$ terms and different vertices have disjoint sets of
child edges. Thus
\[
 P_{\ne o}N_{\rm rad}=\alpha_{\rm out}I+\alpha_{\rm in}A_{\rm ch},
 \qquad \|A_{\rm ch}\|\le\sqrt q.
\]
Consequently
$\|N_{\rm rad}c\|\ge\|P_{\ne o}N_{\rm rad}c\|\ge(\alpha_{\rm out}-\sqrt q\,\alpha_{\rm in})\|c\|$,
so $N_{\rm rad}$ is injective with closed range. For $k=2$, $A_{\rm ch}$ is
the direct sum of two backward shifts and the same estimate holds.
Compatibility gives $\Ker N_{\rm rad}^*=\C f_*$, whence
$\Ran N_{\rm rad}=(\C f_*)^\perp$.
A nonzero base component must be $\varsigma f_*$ for some $\varsigma\ne0$. Its base equation is therefore
solvable exactly when $(V-b)f_*\perp f_*$, which is the stated sum
condition. The edge solution is unique, leaving one scalar degree of
freedom. For $V\equiv b$, the edge solution is zero, and
\[
 \mathsf s_o^{\rm rad}(\{b\})
 =\|f_*\|^{-2}
 =\left(1+\frac{k}{\theta^2-q}\right)^{-1}
 =\frac{\theta^2-q}{\theta^2+1}.
\qedhere
\]
\end{proof}

\section{Further questions}\label{sec:program}
The radial family in \cref{prop:radial,prop:radial-potential} shows
how persistence depends on square-summable compatible base values
and the range of the weighted incidence operator. Two further
questions arise from \cref{prop:junctions}. Removing junctions can
enlarge the incidence kernel, while allowing more terminals per
cell changes the compatibility equation itself.

\begin{problem}[Decorations]\label{prob:decorations}
Consider unbalanced, edge-dependent decorations of $\Tk$ that share
an eigenvalue $\mu$. Determine the space $\Lambda$ of square-summable
compatible base vectors, which has dimension at most one. When is
$\Ran N_\tau$ closed? What is the dimension of $\Ker N_\tau$?
Characterize the decorations for which $\Ker(J^{\mathrm{dec}}_B-\mu)$
is independent of $B$.
\end{problem}

\begin{remark}[Removing two adjacent junctions]\label{ex:diamonds}
Let $V_{\rm rem}\subset V_0$ be the set of removed junctions and let $K$ be multiplication by
$\one_{V_0\setminus V_{\rm rem}}$. If $V_{\rm rem}$ contains the endpoints of an edge
$e$, then $N_i\delta_e$ is nonzero and supported in $V_{\rm rem}$.
Consequently $\delta_e\in\Ker(KN_i)\setminus\Ker N_i$.
By \cref{prop:junctions} the vector $U_i\delta_e$ is an eigenvector
supported on a single cell. Subtracting its projection onto
$\cF_i$ gives a nonzero vector in $U_i(\Ker(KN_i)\ominus\Ker N_i)$.
\end{remark}

\begin{problem}[Complete-graph interactions]\label{prob:complete}
For $K$ as in \cref{ex:diamonds}, how does the geometry of $V_{\rm rem}$
control the spatial decay of the additional modes in
$\Ker(KN_i)\ominus\Ker N_i$? For each of the two diamond lattices,
fix an integer $n_0\ge0$ and suppose every vertex of $\Z^2$ lies
at graph distance at most $n_0$ from $V_{\rm rem}$.
What is the sharp lower bound, as a function of $n_0$, for
$\dist(\mu_i,\spec(H_K)\setminus\{\mu_i\})$ over all such sets $V_{\rm rem}$?
\end{problem}

\begin{problem}[Cells with several terminals]\label{prob:terminals}
Suppose each finite cell meets the base at several vertices and its
Dirichlet eigenspace at $\mu$ may have dimension greater than one.
Let $P_\mu$ be the projection onto $\Ker(D-\mu)$ and let $X$ couple
the base to the cells as in \cref{sec:operators}. The compatibility
equation is $P_\mu Xf=0$, and the modes vanishing on the base form
$\{0\}\oplus(\Ker(D-\mu)\cap\Ker X^*)$. Which conditions on the
terminal values of the cell eigenvectors and the incidence pattern
force $P_\mu X$ to be injective? For recursively constructed cells
as in \cite{PS18}, how does the dimension of the space of cancelling
modes change under one step of the construction?
\end{problem}

\section*{Acknowledgments}
The author thanks Biplab Pal for pointing out relevant work in
the physics literature on the extended Lieb lattice (\cref{ex:extended-lieb})
and the two diamond lattices discussed after \cref{prop:junctions}.

\section*{Declarations}
\paragraph{Funding.}
The author was supported in part by the National Science Foundation under grant DMS-2143369.

\paragraph{Conflicts of interest.}
The author reports that there is no conflict of interest.

\paragraph{Data and code.}
The file \mbox{\small\nolinkurl{Incidence_Kernels_Computational_Supplement.zip}},
submitted with this manuscript as supplementary material, contains
the Python scripts and five tables for Figure~\ref{fig:phase} and
Examples~\ref{ex:extended-lieb}, \ref{ex:m1-radius}
and~\ref{ex:closed-envelope}, together with a reference image for
Figure~\ref{fig:phase}. The scripts reproduce the band edges
and gap boundaries and check the square modes and projection masses.
All proofs are analytic. No external data were used.

\paragraph{Use of AI tools.}
The author used OpenAI's ChatGPT for copyediting,
literature comparisons, \LaTeX{} and TikZ preparation,
and the computational checks described above. It also assisted
with mathematical arguments, including the incidence and isolation
arguments in Section~\ref{sec:protected}, the Schur complement
in Proposition~\ref{prop:junctions}, and the spectral reduction in
Section~\ref{sec:reduction-spectra}. At an earlier stage in the project Anthropic's Claude also suggested
the observations leading to Corollary~\ref{cor:consequences}.
The author takes responsibility for the statements, proofs,
citations, computations and final text.

\end{document}